\documentclass[11pt]{amsart}

\usepackage{amsmath,amssymb,amsthm,mathtools}
\usepackage[margin=1in]{geometry}
\usepackage[colorlinks=true,linkcolor=blue,citecolor=blue,urlcolor=blue]{hyperref}
\usepackage{enumitem}
\usepackage{microtype}
\usepackage{tikz}
\usetikzlibrary{arrows.meta,calc}

\numberwithin{equation}{section}

\newtheorem{theorem}{Theorem}[section]
\newtheorem{proposition}[theorem]{Proposition}
\newtheorem{lemma}[theorem]{Lemma}
\newtheorem{corollary}[theorem]{Corollary}
\theoremstyle{definition}
\newtheorem{definition}[theorem]{Definition}
\newtheorem{hypothesis}[theorem]{Hypothesis}
\theoremstyle{remark}
\newtheorem{remark}[theorem]{Remark}

\newcommand{\R}{\mathbb R}
\newcommand{\Om}{\Omega}
\newcommand{\Gam}{\Gamma}
\newcommand{\HH}{\mathcal H^{n-1}}
\newcommand{\dist}{\operatorname{dist}}
\newcommand{\diam}{\operatorname{diam}}
\newcommand{\tr}{\operatorname{tr}}

\newcommand{\norm}[1]{\left\lVert #1\right\rVert}
\newcommand{\abs}[1]{\left\lvert #1\right\rvert}
\newcommand{\eps}{\varepsilon}
\newcommand{\err}{\mathfrak{e}}
\newcommand{\cA}{\mathcal A}
\newcommand{\cR}{\mathcal R}

\title[Stability for inverse Signorini obstacles]{Stability for an Inverse Signorini Obstacle Problem}
\author{Weinan Wang}
\address{Department of Mathematics, University of Oklahoma, Norman, OK 73019, USA}
\email{ww@ou.edu}
\makeatletter
\@ifundefined{subjclassname@2020}
  {\@namedef{subjclassname@2020}{\textup{2020} Mathematics Subject Classification}}{}
\let\amssetauthors\@setauthors
\renewcommand{\@setauthors}{%
  \amssetauthors
  \begingroup\centering\footnotesize
  \def\author##1{}%
  \def\address##1##2{##2\par}%
  \def\email##1##2{\href{mailto:##2}{\texttt{##2}}\par}%
  \addresses\endgroup
  \global\let\addresses\@empty}
\makeatother
\subjclass[2020]{Primary 35R30; Secondary 35J86, 49J40, 74B05}
\keywords{Inverse obstacle problem, Signorini condition, quantitative unique continuation,
sets of finite perimeter, logarithmic stability}
\date{December 1, 2026}

\hypersetup{
 pdftitle={Stability for an Inverse Signorini Obstacle Problem},
 pdfauthor={Weinan Wang},
 pdfsubject={Quantitative stability for inverse Signorini obstacle problems},
 pdfkeywords={inverse obstacle problem, Signorini problem, quantitative unique continuation, logarithmic stability}
}

\begin{document}

\begin{abstract}
We study recovery of an interior Signorini obstacle from one prescribed
nonconstant exterior potential and the resulting flux on an open boundary
patch. Under uniform geometric bounds, the Hausdorff distance between two
candidate boundaries satisfies a double-logarithmic estimate in terms
of the relative flux error. The obstacles may have several components,
and their contact sets may differ. The proof uses a bound of order $h$
for the boundary work on surfaces at distance $h$ from each obstacle.
For comparison with the obstacle-free body, we obtain a single-logarithmic
bound on the inradius. On each fixed admissible class this gives a positive
lower bound on the relative flux discrepancy. The double-logarithmic estimate
extends to homogeneous isotropic elasticity under a uniform gradient
regularity assumption at the curved contact boundary.
\end{abstract}

\maketitle
\tableofcontents

\section{Introduction}
\label{sec:introduction}

A scalar potential and its outgoing flux are nonnegative on a Signorini
boundary, and their product vanishes. Suppose that the boundary of an interior
obstacle satisfies this condition. We prescribe a potential on the exterior
boundary and measure the resulting flux on an open patch. How far apart can
two obstacle boundaries be if the measured fluxes differ by at most $\eps$?
The unknown is the entire obstacle boundary, including the part on which the
flux vanishes. The contact set, where the potential is
zero, depends on the imposed potential and the obstacle. One application is
to unilateral heat transfer \cite{BenAbdaChaabaneElDabaghiJaoua,KarageorghisLesnicMarin}.

Ben Abda, Chaabane, El Dabaghi and Jaoua studied an unknown planar arc
with prescribed endpoints. For a fixed admissible deformation of the arc
they obtained a local Lipschitz estimate from the change in measured
temperature \cite[RR-3175, Theorem~4, (30)]{BenAbdaChaabaneElDabaghiJaoua}.
Karageorghis, Lesnic and Marin reconstructed circular and elliptic inner
Signorini boundaries numerically from Cauchy data
\cite[Section~3]{KarageorghisLesnicMarin}. Karageorghis and Lesnic also
studied the elastic problem numerically \cite{KarageorghisLesnic}. For
smooth interior obstacles, de Hoop, Lassas, Lu, Oksanen and Zhao proved
uniqueness from one partial boundary measurement. Their proof integrates
the energy over a set of finite perimeter and uses the cancellation of
boundary work on the contact and noncontact sets \cite{DLLOZ}. Zhao used a
partial Dirichlet-to-Neumann map to recover both the obstacle and an
inhomogeneous boundary function \cite{ZhaoInhomogeneous}.

Theorem~\ref{thm:scalarV} bounds the Hausdorff distance between any two
obstacle boundaries in a fixed $C^{2,\alpha_0}$ class with connected
material domain. A sign-changing potential may produce different contact
sets for the two obstacles. In the annular family of
Remark~\ref{rem:smallData}, each solution has both contact and noncontact
patches even as the flux discrepancy tends to zero. If the potential has
one sign, Remark~\ref{rem:signDefinite} reduces the inner condition to
homogeneous Dirichlet or Neumann. Proposition~\ref{prop:pureStability}
then gives a single-logarithmic estimate by the reflection method of
\cite{ABRV}.

Let $u_i$ be the solution for obstacle $O_i$ and let
$d_i(x)=\dist(x,\overline O_i)$. The difference $u_1-u_2$ has small Cauchy
data on the observation patch. To control the energy in the region where
the two material domains differ, we work in the trimmed domain $\Om_\Gam$
of \eqref{eq:OmGam}. For $h>0$ small, let $G^h$ be the component of
$\{x\in\Om_\Gam:d_1(x)>h,\ d_2(x)>h\}$ containing the exterior reference
collar, and put
\[
 U_h=(\Om_\Gam\setminus\overline{G^h})\cap\{d_2>h\}.
\]
Its reduced boundary lies on the two distance surfaces at height $h$.
On the part where $d_2=h$, the transported scalar boundary work is bounded
in absolute value by $CM_1^2h$, where $M_1$ bounds the imposed potential.
At points with small boundary value this follows from the bounded gradient.
At points with larger boundary value the solution satisfies a homogeneous
Neumann condition on a patch whose size is controlled by that value.
On the remaining face we transfer the work from $u_2$ to $u_1$ by
continuation in $G^h$. Gauss--Green then gives an upper bound on the
energy in $U_h$.

If the Hausdorff distance is $d>0$, one obstacle contains a ball disjoint from
the closure of the other. Its radius is comparable to $\min(d,h_0)$, where $h_0$ is fixed.
Propagation of gradient energy gives a lower bound on this ball. For an
arbitrary pair a volume bound on the number of balls in a chain forces $d$
to be small when the relative error is sufficiently small. Comparison of the two signed
distance functions gives a chain of length $O(1+|\log h|)$ and hence the
double-logarithmic modulus. Regularized interior domains and this passage
from an initial estimate to a sharper one also occur in inverse-boundary
and cavity problems \cite{ABRV,MR,MRMemo,Ballerini}. When the comparison
field is harmonic throughout $\Om$, its energy on an inball of the obstacle
has a polynomial lower bound in the radius. This gives the single logarithm
in Corollary~\ref{cor:detection}.

For elasticity the corresponding boundary work is the scalar product of
displacement and traction. Theorem~\ref{thm:elasticV} gives the elastic
estimate under Hypothesis~\ref{hyp:elasticInputs} on the displacement
gradient at the curved contact boundary.

\section{Forward problems, admissible classes, and main results}
\label{sec:setting}

\subsection{Normal conventions}
Throughout, $n\ge2$ and $\Om\subset\R^n$ is a bounded connected domain.  For an obstacle $O\Subset\Om$, put
\[
        D_O:=\Om\setminus\overline O.
\]
We write $m_O$ for the outward unit normal of the obstacle.  The outward
normal of the material domain $D_O$ along $\partial O$ is therefore
\[
        \nu_O:=-m_O.
\]
On the exterior
boundary $\partial\Om$ we write $\nu_\Omega$ for the outward unit normal of $\Om$.

\subsection{The scalar Signorini problem}
Let $f\in C^{2,\alpha_0}(\partial\Om)$, $\alpha_0\in(0,1)$.  Define
\[
 \mathcal K_f(O)
 :=\left\{v\in H^1(D_O):
 v=f\ \text{on }\partial\Om,\quad v\ge0\ \text{on }\partial O\right\}.
\]
The scalar Signorini solution is the unique $u=u(O,f)\in\mathcal K_f(O)$
such that
\begin{equation}
\label{eq:scalarVI}
 \int_{D_O}\nabla u\cdot\nabla(v-u)\,dx\ge0,
 \qquad v\in\mathcal K_f(O).
\end{equation}
Whenever the traces are classical, this is equivalent to
\begin{equation}
\label{eq:scalarStrong}
 \Delta u=0\ \text{in }D_O,\qquad u=f\ \text{on }\partial\Om,
 \qquad
 u\ge0,\quad \partial_{\nu_O}u\ge0,\quad
 u\,\partial_{\nu_O}u=0\ \text{on }\partial O.
\end{equation}
Existence and uniqueness follow from the Lions--Stampacchia theorem; see
\cite{DuvautLions,DLLOZ}.

\subsection{The elastic Signorini problem}
For the elastic extension we use one common homogeneous isotropic tensor for
both candidate obstacles:
\[
 \sigma(u)=2\mu\,\varepsilon(u)+\lambda\,\tr(\varepsilon(u))I,
 \qquad
 \varepsilon(u)=\tfrac12(\nabla u+\nabla u^T),
\]
where
\begin{equation}
\label{eq:elasticCoercivity}
 \mu\ge\mu_0>0,
 \qquad 2\mu+n\lambda\ge\kappa_0>0,
 \qquad |\lambda|+\mu\le\Lambda_0.
\end{equation}
Thus
\[
 \sigma(v):\varepsilon(v)\ge c_{\rm el}|\varepsilon(v)|^2
\]
for every vector field $v$.  On $\partial O$, define
\[
 t=\sigma(u)\nu_O,
 \qquad t_n=t\cdot\nu_O,
 \qquad t_\tau=t-t_n\nu_O,
 \qquad u_n=u\cdot\nu_O.
\]
The frictionless elastic Signorini conditions are
\begin{equation}
\label{eq:elasticStrong}
 \operatorname{div}\sigma(u)=0\ \text{in }D_O,
 \quad u=f\ \text{on }\partial\Om,
 \quad t_\tau=0,
 \quad u_n\le0,
 \quad t_n\le0,
 \quad u_nt_n=0\ \text{on }\partial O.
\end{equation}
Define
\[
 \mathcal K_f^{\rm el}(O)
 :=\{v\in H^1(D_O;\R^n):v=f\text{ on }\partial\Om,
                  \ v\cdot\nu_O\le0\text{ on }\partial O\}.
\]
The elastic solution is the unique $u\in\mathcal K_f^{\rm el}(O)$ satisfying
\begin{equation}
\label{eq:elasticVI}
 \int_{D_O}\sigma(u):\varepsilon(v-u)\,dx\ge0,
 \qquad v\in\mathcal K_f^{\rm el}(O).
\end{equation}
Under the regularity used below, \eqref{eq:elasticVI} is equivalent to
\eqref{eq:elasticStrong}.  See
\cite{KinderlehrerElastic,DuvautLions,DLLOZ}.

\subsection{Admissible obstacles}
Fix $r_0,\rho_0,d_0>0$, $M_0\ge1$ and $0<\alpha_0<1$. The outer
boundary $\partial\Om$ is connected and of class $C^{2,\alpha_0}$.
Write $B'_s$ for the radius-$s$ ball in $\R^{n-1}$ and
$Q_s=B'_s\times(-s,s)$. We decrease $\rho_0$ if necessary so that
$\sqrt2\,\rho_0<d_0$.

\begin{definition}[Admissible obstacle class]
\label{def:class}
The class $\cA=\cA(r_0,\rho_0,d_0,M_0,\alpha_0)$ consists of the nonempty
open sets $O\Subset\Om$ satisfying the following conditions.
\begin{enumerate}[label=(A\arabic*)]
\item At every point of $\partial O$ there are tangent open balls of
radius $r_0$, one in $O$ and one in $\R^n\setminus\overline O$.
\item At every point of $\partial O$, a rigid motion takes the point to
the origin and its outward normal to $e_n$. In these coordinates
$\partial O\cap Q_{\rho_0}$ is the graph in $Q_{\rho_0}$ of a function
$\varphi\in C^{2,\alpha_0}(B'_{\rho_0})$ with
$\varphi(0)=0$, $\nabla\varphi(0)=0$. The obstacle occupies the lower
side of the graph in the cylinder and $D_O$ the upper side. On $B'_{\rho_0}$,
\[
 \rho_0^{-1}\|\varphi\|_\infty+\|\nabla\varphi\|_\infty
 +\rho_0\|D^2\varphi\|_\infty+
 \rho_0^{1+\alpha_0}[D^2\varphi]_{C^{0,\alpha_0}}\le M_0 .
\]
\item $\dist(O,\partial\Om)\ge d_0$ and $D_O$ is connected.
\end{enumerate}
\end{definition}
The obstacle may have several components. Each contains an interior tangent
ball of the prescribed radius, so the number of components is uniformly
bounded. The chart and ball assumptions concern each obstacle separately.
All lengths are nondimensionalized by the fixed scale
\[
 \ell_0:=\min\{r_0,\rho_0,d_0,1\}.
\]
We use the rescaled coordinates $x/\ell_0$ throughout. With the potential
or displacement amplitude fixed, the $L^2$ discrepancy of the flux or
traction on the rescaled patch is $\ell_0^{(3-n)/2}$ times the original
discrepancy.

\subsection{Measurements and nondegeneracy}
Let $\Gam\Subset\partial\Om$ be a nonempty relatively open observation
patch.  For $O_1,O_2\in\cA$, let $u_i=u(O_i,f)$.  In the scalar problem set
\[
 \eps_{\rm sc}:=\norm{\partial_{\nu_\Omega} u_1-\partial_{\nu_\Omega} u_2}_{L^2(\Gam)},
 \qquad
 M_1:=1+\norm{f}_{C^{2,\alpha_0}(\partial\Om)},
\]
and in elasticity set
\[
 \eps_{\rm el}:=\norm{\sigma(u_1)\nu_\Omega-\sigma(u_2)\nu_\Omega}_{L^2(\Gam;\R^n)},
 \qquad
 M_1:=1+\norm{f}_{C^{2,\alpha_0}(\partial\Om;\R^n)}.
\]
For scalar data define
\begin{equation}
\label{eq:m0scalar}
 m_0:=\inf_{c\in\R}\norm{f-c}_{H^{1/2}(\partial\Om)}>0.
\end{equation}
Condition~\eqref{eq:m0scalar} quantifies the nonconstancy assumption of
\cite[Theorem~1]{DLLOZ}. Negative constant data also give uniqueness
\cite[Proposition~6.1]{DLLOZ}. In elasticity let
\[
 \cR:=\{x\mapsto a+Ax:a\in\R^n,\ A^T=-A\}
\]
and assume
\begin{equation}
\label{eq:m0elastic}
 m_0:=\inf_{r\in\cR}\norm{f-r}_{H^{1/2}(\partial\Om;\R^n)}>0.
\end{equation}
Write $F_0=M_1/m_0$. A scalar \emph{a priori constant} depends only on
$n,\Om,\Gam$, the parameters of Definition~\ref{def:class}, and an upper
bound for $F_0$. Elastic constants may also depend on the bounds in
\eqref{eq:elasticCoercivity}, and estimates using
Hypothesis~\ref{hyp:elasticInputs} may depend on its constants.
These dependencies are uniform over the relative positions of the obstacles.
\subsection{The common exterior, the reference ball, and chains}
\label{subsec:reference}
For a pair $O_1,O_2\in\cA$ put
\[
 D_{12}:=\Om\setminus(\overline O_1\cup\overline O_2),
 \qquad
 d_i(x):=\dist(x,\overline O_i)\quad(i=1,2),
\]
so that $d_i=0$ on $\overline O_i$.  The open set $D_{12}$ need not be
connected.  Since $\dist(O_i,\partial\Om)\ge d_0$, the collar
\begin{equation}
\label{eq:collar}
 \mathcal C_0:=\{x\in\Om:\dist(x,\partial\Om)<d_0/2\}
\end{equation}
is contained in $D_{12}$ for every admissible pair, and $d_i>d_0/2$ on
$\mathcal C_0$.

Let
$r_{\partial\Om}>0$ be a tubular radius of the compact $C^{2,\alpha_0}$
hypersurface $\partial\Om$: a constant below its reach, so that every $x$
with $\dist(x,\partial\Om)<r_{\partial\Om}$ has a unique nearest point
$\pi_{\partial\Om}(x)\in\partial\Om$, the map $\pi_{\partial\Om}$ is
continuous there, and, for $\xi\in\partial\Om$ and $0<t<r_{\partial\Om}$,
\[
 \xi-t\,\nu_\Omega(\xi)\in\Om,\qquad \xi+t\,\nu_\Omega(\xi)\notin\overline\Om,\qquad
 \dist\big(\xi\pm t\,\nu_\Omega(\xi),\partial\Om\big)=t ;
\]
in particular $x=\pi_{\partial\Om}(x)-\dist(x,\partial\Om)\,\nu_\Omega(\pi_{\partial\Om}(x))$
for every $x\in\Om$ with $\dist(x,\partial\Om)<r_{\partial\Om}$.
Fix a point $\xi_*\in\Gam$ and a radius $r_\Gam>0$ with
$B(\xi_*,r_\Gam)\cap\partial\Om\subset\Gam$, and put
\begin{equation}
\label{eq:referenceScale}
 \delta_\Gam:=\min\{d_0,\,r_\Gam,\,r_{\partial\Om}\}.
\end{equation}
The \emph{reference ball} is
\[
 B_*:=B(x_*,r_*),\qquad
 x_*:=\xi_*-\tfrac{3\delta_\Gam}{8}\,\nu_\Omega(\xi_*),\qquad
 r_*:=\frac{\delta_\Gam}{64},
\]
where $\nu_\Omega$ is the outward unit normal of $\Om$.  Since
$\dist(x_*,\partial\Om)=3\delta_\Gam/8$,
\[
 4B_*\subset
 \Big\{x\in\Om:\ \frac{\delta_\Gam}{4}
 <\dist(x,\partial\Om)<\frac{\delta_\Gam}{2}\Big\}\subset\mathcal C_0 ,
\]
so $4B_*\subset D_{12}$ for every admissible pair, and $B_*$ does not depend
on the pair.  We also set
\begin{equation}
\label{eq:OmGam}
 \Om_\Gam:=\{x\in\Om:\dist(x,\partial\Om)>\delta_\Gam/4\},
 \qquad
 \mathcal C_\Gam:=\mathcal C_0\cap\Om_\Gam .
\end{equation}

\begin{definition}[Chains]
\label{def:chain}
Let $\mathcal U\subset\R^n$ be open.  A \emph{chain in $\mathcal U$} of
length $N$ is a sequence of balls $B_j=B(x_j,r_j)$, $j=0,\ldots,N$, such that
\[
 B(x_j,4r_j)\subset\mathcal U,
 \qquad |x_{j+1}-x_j|\le\tfrac12r_j,
 \qquad \tfrac12r_j\le r_{j+1}\le2r_j .
\]
We say that it joins $B_0$ to $B_N$, and we call it an admissible chain when
$\mathcal U$ is clear from the context.
\end{definition}

\subsection{Main results}
For $B>0$ put $\omega_B(0)=0$ and, for $\err>0$, set
\[
 \omega_B(\err)=\big[\log\log(e^e+\err^{-1})\big]^{-1/B}.
\]
The exponent $B$ in Theorem~\ref{thm:scalarV} and Proposition~\ref{prop:coarse} depends only on the
fixed geometric data. Their multiplicative constants and the relative
threshold in Proposition~\ref{prop:coarse} may also depend on $F_0$.

\begin{theorem}[Scalar log--log stability]
\label{thm:scalarV}
Let $O_1,O_2\in\cA$, and let the scalar solutions have the same exterior
datum satisfying \eqref{eq:m0scalar}. There exist a priori constants $C,B>0$
such that for every measurement discrepancy,
\begin{equation}
\label{eq:scalarVresult}
 d_H(\partial O_1,\partial O_2)\le C\omega_B(\eps_{\rm sc}/M_1).
\end{equation}
If $\eps_{\rm sc}=0$, then $O_1=O_2$.
\end{theorem}

\begin{proposition}[Coarse estimate]
\label{prop:coarse}
Under the assumptions of Theorem~\ref{thm:scalarV}, there are a priori
constants $C\ge1$, $B>0$ and $\err_*\in(0,1)$ such that if
$0<\err<\err_*$, where $\err=\eps_{\rm sc}/M_1$, then
\begin{equation}
\label{eq:coarseResult}
 d_H(\partial O_1,\partial O_2)
 \le C\big[\log\log\log(C/\err)\big]^{-1/B},
 \qquad d_H(\partial O_1,\partial O_2)\le d_* .
\end{equation}
Here $d_*$ is the geometric radius in Lemma~\ref{lem:relgraph}.
\end{proposition}
\begin{remark}[Data of one sign]
\label{rem:signDefinite}
If $f\le0$ on $\partial\Om$, then Lemma~\ref{lem:sup} gives $u\le0$ in $D_O$,
whereas $u\ge0$ on $\partial O$.  Hence $u$ equals the Dirichlet solution $u_D$ with trace $f$ on
$\partial\Om$ and zero trace on $\partial O$.

If $f\ge0$ on $\partial\Om$, let $u_N\in H^1(D_O)$ be the solution of the
mixed problem with $u_N=f$ on $\partial\Om$ and vanishing flux through
$\partial O$; that is,
$\int_{D_O}\nabla u_N\cdot\nabla\phi\,dx=0$ for every $\phi\in H^1(D_O)$ that
vanishes on $\partial\Om$.  Because $f\ge0$, the function
$\phi=\min\{u_N,0\}$ is such a test function.  It gives
$\nabla\min\{u_N,0\}=0$ in the connected set $D_O$, and $\min\{u_N,0\}$
vanishes on $\partial\Om$; hence $u_N\ge0$ and $u_N\in\mathcal K_f(O)$.
Moreover $v-u_N$ vanishes on $\partial\Om$ for every $v\in\mathcal K_f(O)$,
so $u_N$ satisfies \eqref{eq:scalarVI} with equality, and $u=u_N$ by
uniqueness.

Alessandrini, Beretta, Rosset and Vessella give single-logarithmic
stability for the classical unknown-boundary problems
\cite[Theorems~2.1 and~2.2]{ABRV}. Their Dirichlet theorem prescribes
the potential and measures the flux, as here. Their insulated-boundary
theorem prescribes the exterior flux and measures the potential.
Proposition~\ref{prop:pureStability} uses the same prescribed exterior
potential in both cases. For a sign-changing $f$,
one can still have $u=u_N$ if $u_N\ge0$ on $\partial O$, or $u=u_D$ if
$\partial_{\nu_O}u_D\ge0$ there. These tests depend on $O$.
\end{remark}
\begin{remark}[A lower bound for the modulus]
\label{rem:logOptimal}
The insulated-cavity problem gives a lower bound on the modulus in
Theorem~\ref{thm:scalarV}. Let $\Om=B(0,1)$, fix an integer $m\ge3$ and
a sufficiently large $C^m$ bound $\beta$, and put $\gamma=(n-1)/(2mn)$.
We use the cavity analogue of Proposition~2.3 described in Section~2.2
of \cite{DiCristoRondi}. For every sufficiently small $\delta>0$ there
are two compact sets
$\sigma_1,\sigma_2$, star-shaped with respect to the origin, whose boundaries
are the radial graphs of functions $g_i$ on the sphere $\{|x|=\frac12\}$ with
$\frac12\le g_i\le\frac34$ and $\norm{g_i}_{C^m}\le\beta$, such that
$d_H(\sigma_1,\sigma_2)\ge\delta$ and such that the Dirichlet-to-Neumann maps
of the insulated cavities $\sigma_1$ and $\sigma_2$ differ by at most
$2\exp(-\delta^{-\gamma})$ in the operator norm from $H^{1/2}(\partial\Om)$
to $H^{-1/2}(\partial\Om)$.

Let $O_i$ be the interior of $\sigma_i$.  Since $m\ge3$, the sets $O_i$
belong to one admissible class $\cA$, with parameters depending only on $n$
and $\beta$: the uniform bound in $C^3$ for the radial graphs gives (A1) and
(A2), $\dist(O_i,\partial\Om)\ge\frac14$, and $D_{O_i}$ is connected because
$O_i$ is star-shaped.  Moreover
$d_H(\partial O_1,\partial O_2)\ge d_H(\sigma_1,\sigma_2)$.  Indeed, if
$x\in\sigma_1$ and $\lambda\ge1$ is such that $\lambda x\in\partial O_1$,
then $\dist(\lambda x,\sigma_2)\ge\lambda\,\dist(x,\sigma_2)$, because
$\lambda^{-1}\sigma_2\subset\sigma_2$; it remains to apply this, after
interchanging the indices if necessary, to a point $x$ at which
$\dist(x,\sigma_2)=d_H(\sigma_1,\sigma_2)$.

Now fix a nonconstant datum $f\ge0$ in $C^{2,\alpha_0}(\partial\Om)$.  By
Remark~\ref{rem:signDefinite}, the Signorini solutions $u_i=u(O_i,f)$ are the
insulated-cavity solutions.  Hence
\[
 \norm{\partial_{\nu_\Omega}u_1-\partial_{\nu_\Omega}u_2}_{H^{-1/2}(\partial\Om)}
 \le2\exp(-\delta^{-\gamma})\,\norm{f}_{H^{1/2}(\partial\Om)},
\]
while $\norm{\partial_{\nu_\Omega}u_i}_{H^{1/2}(\partial\Om)}\le CM_1$ by
Lemma~\ref{lem:sup} and the Schauder estimates at $\partial\Om$.  Since
$\norm{g}_{L^2(\partial\Om)}^2\le
C\norm{g}_{H^{-1/2}(\partial\Om)}\norm{g}_{H^{1/2}(\partial\Om)}$, we obtain
\[
 \eps_{\rm sc}\le CM_1\exp\big(-\tfrac12\delta^{-\gamma}\big)
 \qquad\text{and therefore}\qquad
 d_H(\partial O_1,\partial O_2)\ge\delta\ge
 \Big(2\log\frac{CM_1}{\eps_{\rm sc}}\Big)^{-1/\gamma}.
\]
Along this sequence no uniform modulus for the full class can
be $o\big((\log(1/\err))^{-1/\gamma}\big)$ as $\err=\eps_{\rm sc}/M_1\downarrow0$.
In dimension two, an explicit instability example for Neumann-to-Dirichlet
measurements is given in \cite[Theorem~4.1]{AlessandriniRondi}. This example leaves open the optimal rate for pairs whose solutions both
have contact and noncontact patches.
\end{remark}

\begin{corollary}[Obstacle detection]
\label{cor:detection}
Let $O\in\cA$ have inradius $\iota$, let $u_O$ be the scalar Signorini
solution with datum $f$ satisfying \eqref{eq:m0scalar}, and let $u_0$
be the harmonic extension of $f$ to $\Om$. Put
$\err=\|\partial_{\nu_\Omega}(u_O-u_0)\|_{L^2(\Gam)}/M_1$.
There are a priori constants $C,P>0$ and $0<c\le1$ such that
\begin{equation}
\label{eq:detectionThreshold}
 \err\ge c\exp(-C\iota^{-P}).
\end{equation}
For every such discrepancy,
\begin{equation}
\label{eq:detectionResult}
 \iota\le C\big[\log(e+\err^{-1})\big]^{-1/P}.
\end{equation}
Here $P$ may depend on $F_0$. Since $\iota\ge r_0$ on the fixed class,
\eqref{eq:detectionThreshold} separates every admissible obstacle from
the obstacle-free configuration by a positive relative discrepancy.
\end{corollary}

\begin{remark}[A small-error family with mixed contact]
\label{rem:smallData}
Let $\Om=B(0,R)\subset\R^2$, $R=10$, $O=B(0,\rho)$ and impose
$f(\theta)=a+\cos\theta$, $a=1/10$. For the insulated candidate,
\[
 u_N=a+\frac{R}{R^2+\rho^2}\left(r+\frac{\rho^2}{r}\right)\cos\theta .
\]
Its minimum on the inner circle is $a-2\rho R/(R^2+\rho^2)<0$
for $\rho$ near $1$. The angular average of the Dirichlet candidate is
$a\log(r/\rho)/\log(R/\rho)$, so the average of its outgoing
material flux at $r=\rho$ is $-a/[\rho\log(R/\rho)]<0$.
Thus neither candidate satisfies the Signorini conditions. The Signorini
solution has a relatively open patch with positive potential and another
with positive reaction, by continuity and uniqueness of the two classical
boundary problems.

Take $\rho=1$ and $\rho=1+s$ with $s>0$ tending to zero. These obstacles
belong to a common admissible class and their boundary distance is $s$.
A smooth radial diffeomorphism $\Phi_s$ between the material annuli can
be chosen equal to the identity in an outer collar and converging to the
identity in $C^2$. On the fixed annulus the pulled-back solution $v_s$
and the reference solution $v$ have the same closed convex constraint
set, and the coefficient matrices $A_s$ converge uniformly to $I$.
Testing each inequality with the other solution gives
\[
 \int A_s\nabla(v_s-v)\cdot\nabla(v_s-v)
 \le \|I-A_s\|_\infty\|\nabla v\|_2\|\nabla(v_s-v)\|_2 .
\]
Uniform ellipticity and the common exterior trace imply $v_s\to v$ in
$H^1$. The differences are harmonic and vanish on the exterior boundary in
the fixed collar, so boundary regularity gives convergence of their fluxes
in $L^2(\Gam)$. Theorem~\ref{thm:scalarV} gives a positive discrepancy for
each $s>0$.
\end{remark}

\section{Geometric preliminaries}
\label{sec:geometry}

\subsection{Tubular geometry}
For $O\in\cA$ let $d_O(x)=\dist(x,\overline O)$, and let
\[
 b_O(x):=\dist(x,\overline O)-\dist(x,\R^n\setminus O)
\]
be the signed distance to $\partial O$, positive outside $O$.  Thus
$d_O=(b_O)_+$ and $|b_O|=\dist(\cdot,\partial O)$.

\begin{lemma}[Tubular neighborhood and area bounds]
\label{lem:tube}
There are $h_0\in(0,r_0/4)$ and $A_0>0$, depending only on the a priori
geometry, such that for every $O\in\cA$ and $0<h<h_0$:
\begin{enumerate}[label=(\roman*)]
\item every $x$ with $|b_O(x)|<2h_0$ has a unique nearest point
$\pi_O(x)\in\partial O$, the map $\pi_O$ is continuous on
$\{|b_O|<2h_0\}$, one has $x=\pi_O(x)+b_O(x)\,m_O(\pi_O(x))$ there, and
\[
 b_O\big(p+t\,m_O(p)\big)=t,\qquad \pi_O\big(p+t\,m_O(p)\big)=p
 \qquad(p\in\partial O,\ |t|<2h_0);
\]
\item $b_O$ is of class $C^2$ on $\{|b_O|<2h_0\}$, with
\[
 \nabla b_O(x)=m_O(\pi_O(x)),\qquad |D^2b_O(x)|\le\frac{2}{r_0};
\]
the Hessian norm is the operator norm. In particular,
$\nabla d_O(x)=m_O(\pi_O(x))$ whenever $0<d_O(x)<2h_0$;
\item the parallel surface
$\Sigma_h(O)=\{d_O=h\}$ is $C^{1,\alpha_0}$ and is parametrized by
\[
 \Phi_h(p)=p+hm_O(p),\qquad p\in\partial O;
\]
\item
\[
 \HH(\partial O)+\HH(\Sigma_h(O))\le A_0.
\]
\end{enumerate}
\end{lemma}

\begin{proof}
The uniform interior and exterior ball conditions give $\partial O$ reach at
least $r_0$ and bound its principal curvatures by $1/r_0$ in absolute value.
The nearest-point representation on the two-sided tube, the identities in
(i), and the formula for $\nabla b_O$ follow from the tubular-neighborhood
theorem; see \cite{Federer,GT,DelfourZolesio}.  Since $\partial O$ is of
class $C^2$, so is $b_O$ on the tube, and the nonzero eigenvalues of
$D^2b_O(x)$ are $\kappa_j/(1+\kappa_jb_O(x))$, where the $\kappa_j$ are the
suitably signed principal curvatures of $\partial O$ at $\pi_O(x)$; see
\cite[Lemmas~14.16 and~14.17]{GT}.  Because $|\kappa_j|\le1/r_0$ and
$|b_O|<2h_0<r_0/2$, this gives $|D^2b_O|\le2/r_0$.  The tangential Jacobian
of $\Phi_h$ is
\[
 J\Phi_h(p)=\prod_{j=1}^{n-1}(1+h\kappa_j(p)).
\]
For $0<t<h_0$ the Jacobian lies between $(1-h_0/r_0)^{n-1}$
and $(1+h_0/r_0)^{n-1}$. The normal map $(p,t)\mapsto\Phi_t(p)$ is
injective on $\partial O\times(0,h_0)$ by (i). Its image lies in the fixed
bounded set $\{x:\dist(x,\Om)<r_0\}$. Integrating the lower Jacobian
bound over this tube bounds $h_0\HH(\partial O)$ uniformly. The upper
bound then controls $\HH(\Sigma_h(O))$ for every $0<h<h_0$.
\end{proof}

We decrease $h_0$ so that $h_0\le\min\{d_0/4,1\}$.

\subsection{Chains}

\begin{lemma}[From paths to chains]
\label{lem:packing}
There is a constant $C_P$, depending only on $n$ and $\Om$, with the
following property.  Let $S\subset\Om$ be path connected, let $x,y\in S$, and
let $0<\rho\le1$.  Then there are points $w_0=x,w_1,\ldots,w_M=y$ in $S$ with
\[
 |w_{j+1}-w_j|\le\tfrac12\rho\quad(0\le j<M),
 \qquad M\le C_P\,\rho^{-n}.
\]
Consequently, if $\mathcal U$ is an open set such that $B(z,4\rho)\subset\mathcal U$ for every $z\in S$,
then $B(w_0,\rho),\ldots,B(w_M,\rho)$ is a chain in $\mathcal U$ joining
$B(x,\rho)$ to $B(y,\rho)$.
\end{lemma}

\begin{proof}
Let $\gamma:[0,1]\to S$ be a path from $x$ to $y$.  By uniform continuity
there are points $v_0=x,v_1,\ldots,v_m=y$, in order along $\gamma$, with
$|v_{k+1}-v_k|\le\rho/4$.  Put $k_0:=0$, $w_0:=v_0$, and, as long as
$k_j<m$,
\[
 k_{j+1}:=\max\{\,l:\ |v_l-w_j|\le\rho/2\,\},
 \qquad w_{j+1}:=v_{k_{j+1}} .
\]
Since $|v_{k_j+1}-w_j|\le\rho/4$, one has $k_{j+1}>k_j$.  Hence the procedure
reaches $v_m$ after finitely many steps, say $M$ of them, and
$|w_{j+1}-w_j|\le\rho/2$.  By maximality, $|v_l-w_j|>\rho/2$ for every
$l>k_{j+1}$; in particular $|w_i-w_j|>\rho/2$ whenever $i\ge j+2$.  The
points $w_j$ of even index are therefore pairwise more than $\rho/2$ apart,
and likewise those of odd index.  So the balls $B(w_j,\rho/4)$ of one index
parity are disjoint, and they are contained in the bounded set
$\Om^1:=\{z:\dist(z,\Om)<1\}$.  Comparing volumes gives
$M+1\le2\,|\Om^1|/|B_{\rho/4}|=:C_P\rho^{-n}$.  The last assertion is
immediate from Definition~\ref{def:chain}, since all radii are equal.
\end{proof}

\begin{lemma}[Connected cores]
\label{lem:cores}
Let $O\in\cA$.
\begin{enumerate}[label=(\roman*)]
\item For $0\le a<2h_0$ and $0\le b<\min\{r_{\partial\Om},d_0/2\}$, the set
\[
 \{x\in\Om:\ d_O(x)>a,\ \dist(x,\partial\Om)>b\}
\]
is path connected.
\item The set $\mathcal C_\Gam$ of \eqref{eq:OmGam} is path connected.
\end{enumerate}
\end{lemma}

\begin{proof}
(i) Let $y_1,y_2$ belong to the set.  Choose numbers $a',b'$ with
\[
 a<a'\le\min_{i}d_O(y_i),\quad a'<2h_0,
 \qquad
 b<b'\le\min_{i}\dist(y_i,\partial\Om),\quad b'<\min\{r_{\partial\Om},d_0/2\},
\]
and define $P:D_O\to D_O$ and $Q:\Om\to\Om$ by
\begin{align*}
 P(x)&:=\begin{cases}
 \pi_O(x)+a'\,m_O(\pi_O(x)), & d_O(x)<a',\\
 x, & d_O(x)\ge a',
 \end{cases}
 \\
 Q(x)&:=\begin{cases}
 \pi_{\partial\Om}(x)-b'\,\nu_\Omega(\pi_{\partial\Om}(x)), & \dist(x,\partial\Om)<b',\\
 x, & \dist(x,\partial\Om)\ge b'.
 \end{cases}
\end{align*}
By Lemma~\ref{lem:tube}(i) and the choice of $r_{\partial\Om}$, the two
branches of each definition agree on the interface, both maps are continuous,
and
\[
 d_O(P(x))=\max\{d_O(x),a'\},\qquad
 \dist(Q(x),\partial\Om)=\max\{\dist(x,\partial\Om),b'\}.
\]
The map $P$ moves only points of $\{d_O<a'\}$ and sends them to
$\{d_O=a'\}$.  On $\{d_O\le a'\}$ one has
$\dist(\cdot,\partial\Om)\ge d_0-2h_0\ge d_0/2>b'$, because
$\dist(O,\partial\Om)\ge d_0$ and $h_0\le d_0/4$.  The map $Q$ moves only
points of $\{\dist(\cdot,\partial\Om)<b'\}$ and sends them to
$\{\dist(\cdot,\partial\Om)=b'\}$, a set on which $d_O>d_0/2\ge2h_0>a'$.
Consequently $R:=Q\circ P$ is continuous on $D_O$, fixes $y_1$ and $y_2$,
and satisfies $d_O(R(x))\ge a'>a$ and $\dist(R(x),\partial\Om)\ge b'>b$ for
every $x\in D_O$.  Since $D_O$ is open and connected by (A3), there is a path
$\gamma$ in $D_O$ from $y_1$ to $y_2$, and $R\circ\gamma$ is a path between
the same points inside the set in question.

(ii) Put $s_*:=3\delta_\Gam/8<r_{\partial\Om}$ and
$\Lambda:=\{\xi-s_*\nu_\Omega(\xi):\xi\in\partial\Om\}$. The connected
manifold $\partial\Om$ is path connected, so its continuous image $\Lambda$
is path connected. Every point of $\Lambda$ lies at distance
$s_*\in(\delta_\Gam/4,d_0/2)$ from $\partial\Om$. Let $y\in\mathcal C_\Gam$, let
$p\in\partial\Om$ be a nearest point, and $t:=|y-p|$.  For $0<s\le t$ the
point $y_s:=p+(s/t)(y-p)$ satisfies
$\dist(y_s,\partial\Om)=s$: indeed $|y_s-p|=s$, while for
$q\in\partial\Om$ one has $|y_s-q|\ge|y-q|-|y-y_s|\ge t-(t-s)=s$.  In
particular the segment $\{y_\sigma:s\le\sigma\le t\}$ joins $y_s$ to
$y\in\Om$ without meeting $\partial\Om$, so $y_s\in\Om$, and $p$ is a
nearest point of $y_s$.  If
$t\ge s_*$, the segment $\{y_s:s_*\le s\le t\}$ stays in $\mathcal C_\Gam$
and ends at $y_{s_*}=p-s_*\nu_\Omega(p)\in\Lambda$.  If $t<s_*$, then $y=p-t\,\nu_\Omega(p)$,
and the normal segment $\{p-s\,\nu_\Omega(p):t\le s\le s_*\}$ stays in
$\mathcal C_\Gam$ and ends in $\Lambda$.  Hence every point of
$\mathcal C_\Gam$ is joined to $\Lambda$ inside $\mathcal C_\Gam$.
\end{proof}

We use interior chains of balls, as in \cite{MartioSarvas,Jones}.
The following bound depends on the clearances at the two endpoints.
\begin{lemma}[Uniform interior chains]
\label{lem:chains}
There exist a priori constants $\rho_*\in(0,h_0/4]$ and $N_*\ge1$ such that
the following holds for every $O\in\cA$, with $c_*:=1/8$. Write
$\delta_D(x):=\min\{d_O(x),\dist(x,\partial\Om)\}$ for $x\in D_O$. For all
$x,y\in D_O$ and all $0<s_x,s_y\le\rho_*$ with $\delta_D(x)\ge s_x$ and
$\delta_D(y)\ge s_y$, there is a chain $B_0,\dots,B_N$ in $D_O$, in the sense
of Definition~\ref{def:chain}, such
that $B_0=B(x,c_*s_x)$, $B_N=B(y,c_*s_y)$, and
\begin{equation}
\label{eq:chainCount}
 N\le N_*\big(1+\log(\rho_*/s_x)+\log(\rho_*/s_y)\big).
\end{equation}
If $\delta_D(x)\ge\rho_*$, one may take $s_x=\rho_*$. More generally, let
$r\ge c_*s_x$ and $B(x,4r)\subset D_O$. The chain may start at $B(x,r)$
by adjoining at most $2+\log_2(r/(c_*s_x))$ concentric balls. The bound
\eqref{eq:chainCount} still holds after increasing $N_*$.
\end{lemma}

\begin{proof}
Set $\rho_*:=\tfrac1{32}\min\{h_0,r_{\partial\Om},d_0\}$. For either
endpoint $z$ and its prescribed scale $s$, we construct a curve
$z(t)$, $s\le t\le\rho_*$, with $z(s)=z$,
$\delta_D(z(t))\ge t$, and $|z(t)-z(t')|\le|t-t'|$. Write $a=\delta_D(z)$.
If $a\ge\rho_*$, take $z(t)=z$. Otherwise $z$ lies in exactly one of the
two collars of width $\rho_*$ about $\partial O$ and $\partial\Om$,
which are disjoint since $2\rho_*<d_0$. Let $p$ be its unique nearest
point on that boundary. The unit normal into $D_O$ at $p$ is
$v=m_O(p)$ on $\partial O$ and $v=-\nu_\Omega(p)$ on $\partial\Om$.
Set $z(t)=z+(t-a)_+v$. For $t\ge a$, the tubular representation
gives distance $t$ to the same boundary, and distance at least
$d_0-t>t$ to the other boundary. For $t\le a$ the curve is constant.
This proves the asserted clearance and speed bounds.

Starting at $t_0=s$, take $t_{j+1}=\min\{(1+c_*/2)t_j,\rho_*\}$ until
$t_j=\rho_*$. The balls $B(z(t_j),c_*t_j)$ have fourfold dilates in $D_O$.
Successive centers are at distance at most $c_*t_j/2$ and successive
radii differ by a factor at most $1+c_*/2$. These balls form a chain
in either order, using at most $2+\log(\rho_*/s)/\log(1+c_*/2)$ balls.

The curves from $x$ and $y$ end in $\{\delta_D\ge\rho_*\}$. By
Lemma~\ref{lem:cores}(i), $S:=\{\delta_D>\rho_*/2\}\subset D_O$ is path
connected. For every $w\in S$ we have $B(w,4c_*\rho_*)\subset D_O$,
as $4c_*=1/2$. Lemma~\ref{lem:packing} joins the two final balls, whose centers belong to
$S$, by a chain in $D_O$ of radius $c_*\rho_*$ and length at most
$C_P(c_*\rho_*)^{-n}$. Concatenating the three chains proves
\eqref{eq:chainCount}. If $\delta_D(x)\ge\rho_*$, one may take
$s_x=\rho_*$ in this construction.

To join the concentric balls at $x$, double the initial radius $c_*s_x$
until the next doubling would exceed $r$, and append the radius $r$ if needed.
Every fourfold dilate lies in $B(x,4r)$, and the number of balls is at most
$2+\log_2(r/(c_*s_x))$.
Since $r\le\diam(\Om)$ and $\rho_*$ is fixed, this count is absorbed by
\eqref{eq:chainCount} after enlarging $N_*$.
\end{proof}

\subsection{The core and the retracted region}
\label{subsec:retraction}
\begin{figure}[htbp]
\centering
\begin{tikzpicture}[
  x=1.18cm,y=1.18cm,
  >={Stealth[length=2mm]},
  lab/.style={font=\small,fill=white,fill opacity=.88,text opacity=1,
              inner sep=1.5pt}
]
  \path[fill=blue!6,rounded corners=2pt]
    (-3.15,-1.98) rectangle (3.15,1.98);
  \draw[thick,rounded corners=2pt]
    (-3.15,-1.98) rectangle (3.15,1.98);
  \node[lab] at (-2.82,1.68) {$\Om_\Gam$};

  \path[fill=gray!28] (-1,0) circle (1.45);
  \path[fill=gray!42] (0.75,0) circle (1.45);

  \begin{scope}
    \clip (-1,0) circle (1.73);
    \path[fill=green!55!black,fill opacity=.38,even odd rule]
      (-3.2,-2.1) rectangle (3.2,2.1)
      (0.75,0) circle (1.73);
  \end{scope}

  \draw[thick] (-1,0) circle (1.45);
  \draw[thick] (0.75,0) circle (1.45);
  \draw[thin,densely dashed] (-1,0) circle (1.73);
  \draw[thin,densely dashed] (0.75,0) circle (1.73);

  \begin{scope}[shift={(-1,0)}]
    \draw[very thick,green!45!black]
      (59.6:1.73) arc[start angle=59.6,end angle=300.4,radius=1.73];
  \end{scope}
  \begin{scope}[shift={(0.75,0)}]
    \draw[very thick,purple!80!black,densely dashed]
      (120.4:1.73) arc[start angle=120.4,end angle=239.6,radius=1.73];
  \end{scope}

  \draw[<->,thin] (-0.98,0.08)--(-0.70,0.08)
    node[midway,above,font=\scriptsize] {$h$};
  \draw[<->,thin] (-2.73,0.08)--(-2.45,0.08)
    node[midway,above,font=\scriptsize] {$h$};

  \node[lab] at (-1.72,-0.02) {$U_h$};
  \node[lab] at (2.62,1.62) {$G^h$};
  \node[lab] at (-2.86,1.22) {$F^1_h$};
  \draw[->,green!45!black] (-2.76,1.12)--(-2.53,0.92);
  \node[lab] at (-0.12,1.76) {$F^2_h$};
  \draw[->,purple!80!black] (-0.22,1.62)--(-0.44,1.27);
  \node[lab] at (-1.45,-0.82) {$O_1$};
  \node[lab] at (1.35,-0.62) {$O_2$};
  \node[lab] at (-2.38,-1.72) {$\{d_1=h\}$};
  \node[lab] at (2.38,-1.72) {$\{d_2=h\}$};
\end{tikzpicture}
\caption{Two overlapping disks and their parallel surfaces $\{d_i=h\}$
  (dashed). The core $G^h$ lies outside both parallel surfaces. The
  shaded region $U_h$ has an outer face $F^1_h$ on $\{d_1=h\}$ (heavy
  solid arc) and a wall $F^2_h$ on $\{d_2=h\}$ (heavy dashed arc).}
\label{fig:retraction}
\end{figure}
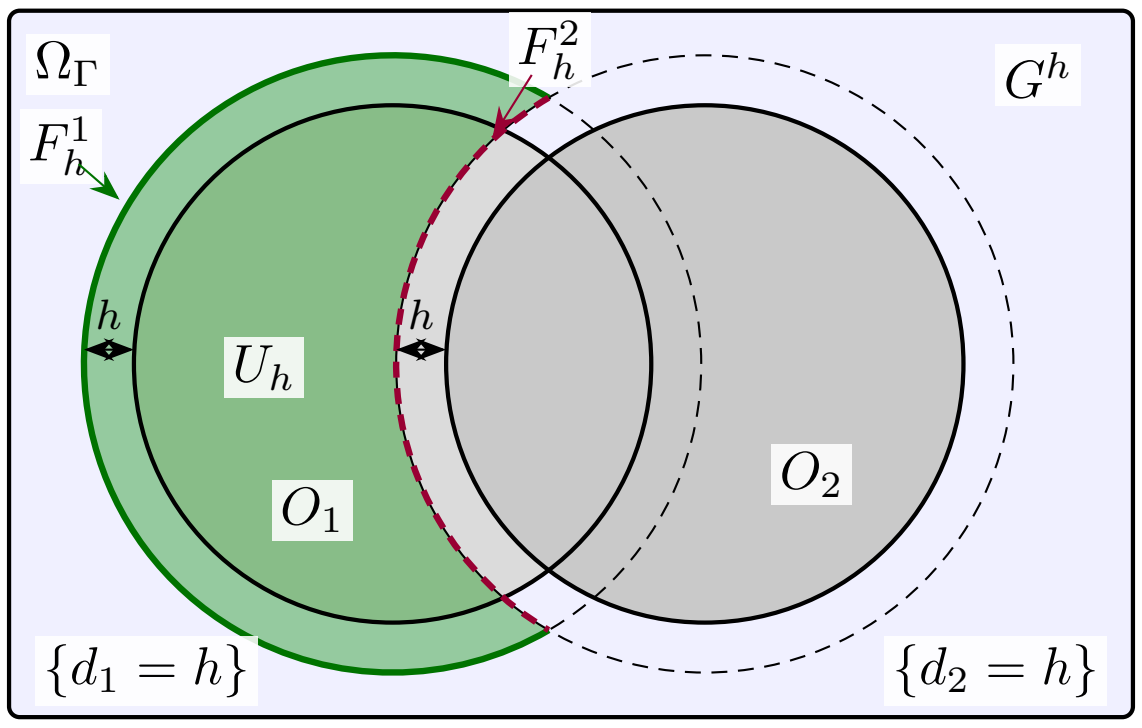

Fix a pair $O_1,O_2\in\cA$ and put
\begin{equation}
\label{eq:hone}
 h_1:=\tfrac14\min\{h_0,\ \delta_\Gam\}.
\end{equation}
For $0<h<h_1$ let
\begin{equation}
\label{eq:retraction}
 E_h:=\{x\in\Om_\Gam:\ d_1(x)>h,\ d_2(x)>h\}.
\end{equation}
The collar $\mathcal C_\Gam$ is connected by Lemma~\ref{lem:cores}(ii), and
it is contained in $E_h$ because $d_i>d_0/2>h$ on $\mathcal C_0$.  We define
the \emph{core} $G^h$ as the connected component of $E_h$ that contains
$\mathcal C_\Gam$, and the \emph{retracted region}
\[
 U_h:=\{x\in\Om_\Gam\setminus\overline{G^h}:\ d_2(x)>h\}.
\]
By Lemma~\ref{lem:slice}(i), $\overline{U_h}\Subset D_{O_2}$, so $u_2$
solves its field equation in a neighborhood of $\overline{U_h}$. We write
\[
 \Sigma^i_h:=\Sigma_h(O_i)=\{d_i=h\},
 \qquad
 m_i:=\nabla d_i=m_{O_i}\circ\pi_{O_i}\quad\text{on }\{0<d_i<2h_0\}.
\]
Figure~\ref{fig:retraction} shows the construction for two overlapping disks.

\begin{lemma}[Structure of the retracted region]
\label{lem:slice}
Let $O_1,O_2\in\cA$ and $0<h<h_1$.
\begin{enumerate}[label=(\roman*)]
\item $U_h$ is open,
\[
 \overline{U_h}\subset\{x\in\Om:\ \dist(x,\partial\Om)\ge d_0/2,\ d_2(x)\ge h\},
\]
and $\{x\in O_1:\ d_2(x)>h\}\subset U_h$.
\item $\partial U_h\subset\Sigma^1_h\cup\Sigma^2_h$.  Consequently $U_h$ is a
set of finite perimeter, and
$\partial^*U_h\subset\partial U_h\subset\Sigma^1_h\cup\Sigma^2_h$.
\item On the \emph{wall} $F^2_h:=\partial^*U_h\cap\Sigma^2_h$ one has
$\nu_{U_h}=-m_2$.
\item The \emph{outer face} $F^1_h:=\partial U_h\setminus\Sigma^2_h$ is
contained in $\Sigma^1_h\cap\partial G^h\cap\{d_2>h\}$.  Every $x\in F^1_h$
has a neighborhood in which $U_h$ coincides with $\{d_1<h\}$; hence
$F^1_h\subset\partial^*U_h$ and $\nu_{U_h}=m_1$ on $F^1_h$.
\item $\partial^*U_h=F^1_h\cup F^2_h$, and the union is disjoint.
\end{enumerate}
\end{lemma}

\begin{proof}
(i) The sets $\Om_\Gam\setminus\overline{G^h}$ and $\{d_2>h\}$ are open.
Every $x\in\Om_\Gam$ with $\dist(x,\partial\Om)<d_0/2$ belongs to
$\mathcal C_\Gam\subset G^h$; hence
$U_h\subset\{\dist(\cdot,\partial\Om)\ge d_0/2\}$, and the inclusion for the
closure follows from the continuity of the two distance functions.  Finally,
$G^h\subset\{d_1>h\}$ gives $\overline{G^h}\subset\{d_1\ge h\}$, which does
not meet $O_1$, where $d_1=0$; since
$O_1\subset\{\dist(\cdot,\partial\Om)\ge d_0\}\subset\Om_\Gam$, the last
inclusion in (i) follows.

(ii) Let $x\in\partial U_h$.  By (i), $\dist(x,\partial\Om)\ge d_0/2>\delta_\Gam/4$
and $d_2(x)\ge h$.  Suppose that $d_2(x)>h$.  Then $x$ belongs to the open
set $\Om_\Gam\cap\{d_2>h\}$ but not to $U_h$, so $x\in\overline{G^h}$.  If
$x$ belonged to the open set $G^h$, a neighborhood of $x$ would be disjoint
from $U_h$; hence $x\in\partial G^h$.  Since $G^h$ is a connected component
of the open set $E_h$, we have $\partial G^h\subset\partial E_h$, and every
point of $\partial E_h$ satisfies $\dist(\cdot,\partial\Om)=\delta_\Gam/4$,
or $d_1=h$, or $d_2=h$.  The first and the third alternative are excluded,
so $d_1(x)=h$.  We have shown
\begin{equation}
\label{eq:outerFace}
 \partial U_h\setminus\Sigma^2_h
 \subset\Sigma^1_h\cap\partial G^h\cap\{d_2>h\},
\end{equation}
and in particular $\partial U_h\subset\Sigma^1_h\cup\Sigma^2_h$.  By
Lemma~\ref{lem:tube}(iv), $\HH(\partial U_h)\le2A_0<\infty$.  A set whose
topological boundary has finite $\HH$-measure has finite perimeter; see
\cite[Proposition~3.62]{AFP}, which is used in the same way in \cite{DLLOZ}.
The reduced boundary of a set of finite perimeter is contained in its
topological boundary.

(iii) Let $x\in F^2_h$.  Since $0<h<h_0$, the function $d_2$ is $C^1$ near
$x$ with $|\nabla d_2|=1$, so $\{d_2>h\}$ is, near $x$, a $C^1$ domain with
outer unit normal $-m_2(x)$ at $x$.  As $\rho\downarrow0$, the blow-ups
$(U_h-x)/\rho$ converge in $L^1_{\rm loc}$ to the half-space
$\{y:y\cdot\nu_{U_h}(x)<0\}$ because $x\in\partial^*U_h$ (see
\cite[Chapter~15]{Maggi}), and the blow-ups of $\{d_2>h\}$ converge to
$\{y:y\cdot m_2(x)>0\}$.  The inclusion $U_h\subset\{d_2>h\}$ passes to the
limit. Both half-spaces have the same density in every ball centered at
the origin. Their inclusion therefore implies equality up to a null set,
and $\nu_{U_h}(x)=-m_2(x)$.

(iv) The inclusion is \eqref{eq:outerFace}.  Let $x\in F^1_h$.  Since
$d_2(x)>h$, $\dist(x,\partial\Om)\ge d_0/2$, and $d_1$ is $C^1$ near $x$ with
$|\nabla d_1|=1$, the implicit function theorem gives a coordinate
neighborhood $B$ of $x$ contained in $\Om_\Gam\cap\{d_2>h\}$ that maps
diffeomorphically to a ball centered at the origin, with $\{d_1=h\}$
mapped to its equator. In particular,
\[
 B^+:=B\cap\{d_1>h\},\qquad B^-:=B\cap\{d_1<h\}
\]
are connected and $B\cap\{d_1\ge h\}\subset\overline{B^+}$. Then
$B^+\subset E_h$.  Because $x\in\partial G^h$ and $G^h\subset\{d_1>h\}$, the
set $B^+$ meets $G^h$; being connected and contained in $E_h$, it lies in the
component $G^h$.  Therefore $B\cap\{d_1\ge h\}\subset\overline{G^h}$.  On the
other hand $\overline{G^h}\subset\{d_1\ge h\}$ does not meet $B^-$.  Since
$B\subset\Om_\Gam\cap\{d_2>h\}$, we conclude that
\[
 U_h\cap B=B\setminus\overline{G^h}=B^- .
\]
Thus $U_h$ coincides near $x$ with the $C^1$ domain $\{d_1<h\}$, whose outer
unit normal at $x$ is $\nabla d_1(x)=m_1(x)$.  It follows that
$x\in\partial^*U_h$ and $\nu_{U_h}(x)=m_1(x)$.

(v) By (ii), a point of $\partial^*U_h$ lies in $\partial U_h$; it belongs
either to $\Sigma^2_h$, hence to $F^2_h$, or to
$\partial U_h\setminus\Sigma^2_h=F^1_h$.  Conversely
$F^1_h\subset\partial^*U_h$ by (iv).  The two sets are disjoint by
definition.
\end{proof}

\begin{remark}[Pockets, channels, and layers]
\label{rem:pockets}
Every component of $E_h$ distinct from $G^h$ lies in $U_h$.
A path in $\Om_\Gam$ from such a component to $\mathcal C_\Gam$ must
meet $\{d_1\le h\}\cup\{d_2\le h\}$. The portion of $O_1$ with $d_2>h$
also lies in $U_h$ by Lemma~\ref{lem:slice}(i). Points of $\partial O_1$
inside $U_h$ are interior points of $D_{O_2}$, so $u_2$ is smooth across
that portion of $\partial O_1$ in both problems. The boundary integral
in Section~\ref{sec:power} is over $F^1_h\cup F^2_h$.
\end{remark}

\subsection{Protrusion balls}

\begin{lemma}[Hausdorff separation produces an interior energy ball]
\label{lem:protrusion}
Let
\[
 d=d_H(\partial O_1,\partial O_2).
\]
If $d>0$, then, after possibly interchanging the indices, there exist a
point $z_d$ and
\begin{equation}
\label{eq:rd}
 r_d=c_d\min\{d,h_0\},\qquad c_d:=\tfrac1{128},
\end{equation}
such that
\begin{equation}
\label{eq:protrusion-ball}
 B(z_d,2r_d)\subset O_1\setminus\overline O_2,
 \qquad
 \dist(B(z_d,2r_d),O_2)\ge 8r_d.
\end{equation}
Consequently $B(z_d,r_d)\subset U_h$ for every $0<h<\min\{h_1,8r_d\}$.
\end{lemma}

\begin{proof}
Choose, after interchanging the obstacles if necessary,
$x\in\partial O_1$ with
$\dist(x,\partial O_2)\ge d/2$, and let $r_d$ be as in \eqref{eq:rd}; thus
$r_d\le d/128$ and $16r_d<r_0$.

If $x\notin\overline O_2$, set
$z_d=x-4r_dm_{O_1}(x)$.  The interior tangent ball
$B(x-r_0m_{O_1}(x),r_0)$ of $O_1$ at $x$ contains $B(z_d,2r_d)$: the point
$z_d$ lies on its diameter at distance $4r_d\ge2r_d$ from the boundary
sphere.  Moreover, $\dist(x,O_2)=\dist(x,\partial O_2)$ and
\[
 \dist(B(z_d,2r_d),O_2)
 \ge \dist(x,O_2)-|z_d-x|-2r_d
 \ge d/2-6r_d\ge 8r_d,
\]
because $r_d\le d/28$.  This is \eqref{eq:protrusion-ball}.

If $x\in\overline O_2$, then $x\in O_2$, because $x\notin\partial O_2$, and
$B(x,d/2)\subset O_2$.  Set $z_d=x+16r_dm_{O_1}(x)$.  Since
$18r_d\le d/2$,
\[
 B(z_d,2r_d)\subset B(x,18r_d)\subset O_2 .
\]
Let $B^{\rm ext}:=B(x+r_0m_{O_1}(x),r_0)$ be the exterior tangent
ball of $O_1$ at $x$, so that $B^{\rm ext}\cap O_1=\emptyset$.  Since
$16r_d<r_0$, the point $z_d$ lies in $B^{\rm ext}$ at
distance $16r_d$ from its boundary sphere; consequently
\[
 \dist\big(B(z_d,2r_d),O_1\big)\ge14r_d\ge8r_d,
\]
and $B(z_d,2r_d)\subset O_2\setminus\overline O_1$.  Interchanging the
indices, this is \eqref{eq:protrusion-ball} with the same constants.

The last assertion follows from Lemma~\ref{lem:slice}(i), because
$d_2\ge8r_d>h$ on $B(z_d,r_d)\subset O_1$.
\end{proof}

\subsection{Close pairs: comparison of the distance functions}

The following distance comparison plays the role of the relative-graph
property in \cite[Proposition~3.6]{ABRV}. It controls the two signed
distance functions and their gradients on a tube of fixed width.

\begin{lemma}[Close pairs]
\label{lem:relgraph}
Put
\begin{equation}
\label{eq:dstar}
 d_*:=\frac{h_0^2}{8r_0}.
\end{equation}
Let $O_1,O_2\in\cA$ satisfy $d:=d_H(\partial O_1,\partial O_2)\le d_*$, and
write $b_i:=b_{O_i}$.  Then:
\begin{enumerate}[label=(\roman*)]
\item $|d_1-d_2|\le d$ and $|b_1-b_2|\le2d$ on $\R^n$;
\item for every $z$ with $|b_1(z)|\le h_0$,
\[
 |\nabla b_1(z)-\nabla b_2(z)|\le4\sqrt{2d/r_0},
 \qquad
 \nabla b_1(z)\cdot\nabla b_2(z)\ge\tfrac12 .
\]
\end{enumerate}
\end{lemma}

\begin{proof}
Let $e_i:=\dist(\cdot,\R^n\setminus O_i)$, so that $b_i=d_i-e_i$; the
functions $d_i$ and $e_i$ are $1$-Lipschitz.  By the definition of $d$, every
point of $\partial O_2$ is within distance $d$ of $\partial O_1$, and
conversely. Since $h_0<r_0/4$, we have $d\le d_*<h_0/32$.

\smallskip
\noindent\emph{Step 1: $\overline O_2\subset\{d_1\le d\}$.}
The set $A:=\{x\in\Om:d_1(x)>d\}$ is connected by
Lemma~\ref{lem:cores}(i), applied with $a=d$ and $b=0$.  It does not meet
$\partial O_2$, because $d_1(q)\le\dist(q,\partial O_1)\le d$ for
$q\in\partial O_2$.  Hence $A\subset O_2$ or $A\cap\overline O_2=\emptyset$.
But $A$ contains the collar $\mathcal C_0$, on which $d_1>d_0/2>d$, and
$\mathcal C_0\cap O_2=\emptyset$.  Therefore $A\cap\overline O_2=\emptyset$,
which is the claim since $\overline O_2\subset\Om$.

\smallskip
\noindent\emph{Step 2: $\{e_1>d\}\subset O_2$.}
Interchanging the indices in Step~1 gives $d_2\le d$ on $\overline O_1$.
Suppose $e_1(x)>d$ and $x\notin O_2$. Then $x\in O_1$,
$s:=b_2(x)=d_2(x)\in[0,d]$, and $p:=\pi_{O_2}(x)$ is defined. Choose
$\eta>0$ so that $d+\eta<2h_0$ and $d+\eta-s<e_1(x)$. By
Lemma~\ref{lem:tube}(i), the point $y=p+(d+\eta)m_{O_2}(p)$ satisfies
$|y-x|=d+\eta-s<e_1(x)$, so $y\in O_1$. But $d_2(y)=d+\eta>d$,
contrary to the inclusion just proved.

\smallskip
\noindent\emph{Step 3: proof of (i).}
Let $x\in\R^n$ and let $q\in\overline O_2$ with $|x-q|=d_2(x)$.  By Step~1,
\[
 d_1(x)\le d_1(q)+|x-q|\le d+d_2(x).
\]
Next, if $x\notin O_2$, then $e_2(x)=0$ and $e_1(x)\le d$ by Step~2.  If
$x\in O_2$, let $q\in\partial O_2$ with $|x-q|=e_2(x)$; since $q\notin O_2$,
Step~2 gives $e_1(q)\le d$ and hence $e_1(x)\le e_1(q)+|x-q|\le d+e_2(x)$.
The hypotheses are symmetric in the two obstacles, so the same inequalities
hold with the indices interchanged.  Thus $|d_1-d_2|\le d$ and
$|e_1-e_2|\le d$, and consequently $|b_1-b_2|\le2d$.

\smallskip
\noindent\emph{Step 4: proof of (ii).}
If $d=0$, then $b_1=b_2$ by (i) and there is nothing to prove; let $d>0$.
Let $|b_1(z)|\le h_0$ and $\rho:=\sqrt{2dr_0}$.  By \eqref{eq:dstar},
$\rho\le h_0/2$ and $2d\le h_0/4$.  Hence on the closed ball
$\overline{B(z,\rho)}$ we have $|b_1|\le3h_0/2$ and, by (i),
$|b_2|\le|b_1|+2d\le7h_0/4<2h_0$.  By Lemma~\ref{lem:tube}(ii), the function
$g:=b_1-b_2$ is of class $C^2$ in a neighborhood of this ball, with
$|D^2g|\le4/r_0$, while $|g|\le2d$ by (i).  For a unit vector $e$, Taylor's
formula along the segment from $z$ to $z+\rho e$ gives
\[
 \rho\,|\nabla g(z)\cdot e|
 \le|g(z+\rho e)|+|g(z)|+\frac{\rho^2}{2}\cdot\frac4{r_0}
 \le4d+\frac{2\rho^2}{r_0},
\]
so that
\[
 |\nabla g(z)|\le\frac{4d}{\rho}+\frac{2\rho}{r_0}=4\sqrt{2d/r_0} .
\]
Finally, since $|\nabla b_1|=|\nabla b_2|=1$,
\[
 \nabla b_1(z)\cdot\nabla b_2(z)=1-\tfrac12|\nabla b_1(z)-\nabla b_2(z)|^2
 \ge1-\frac{16d}{r_0}\ge\frac12,
\]
because $d\le h_0/8<r_0/32$.
\end{proof}

\subsection{Chains from the reference ball to the core}

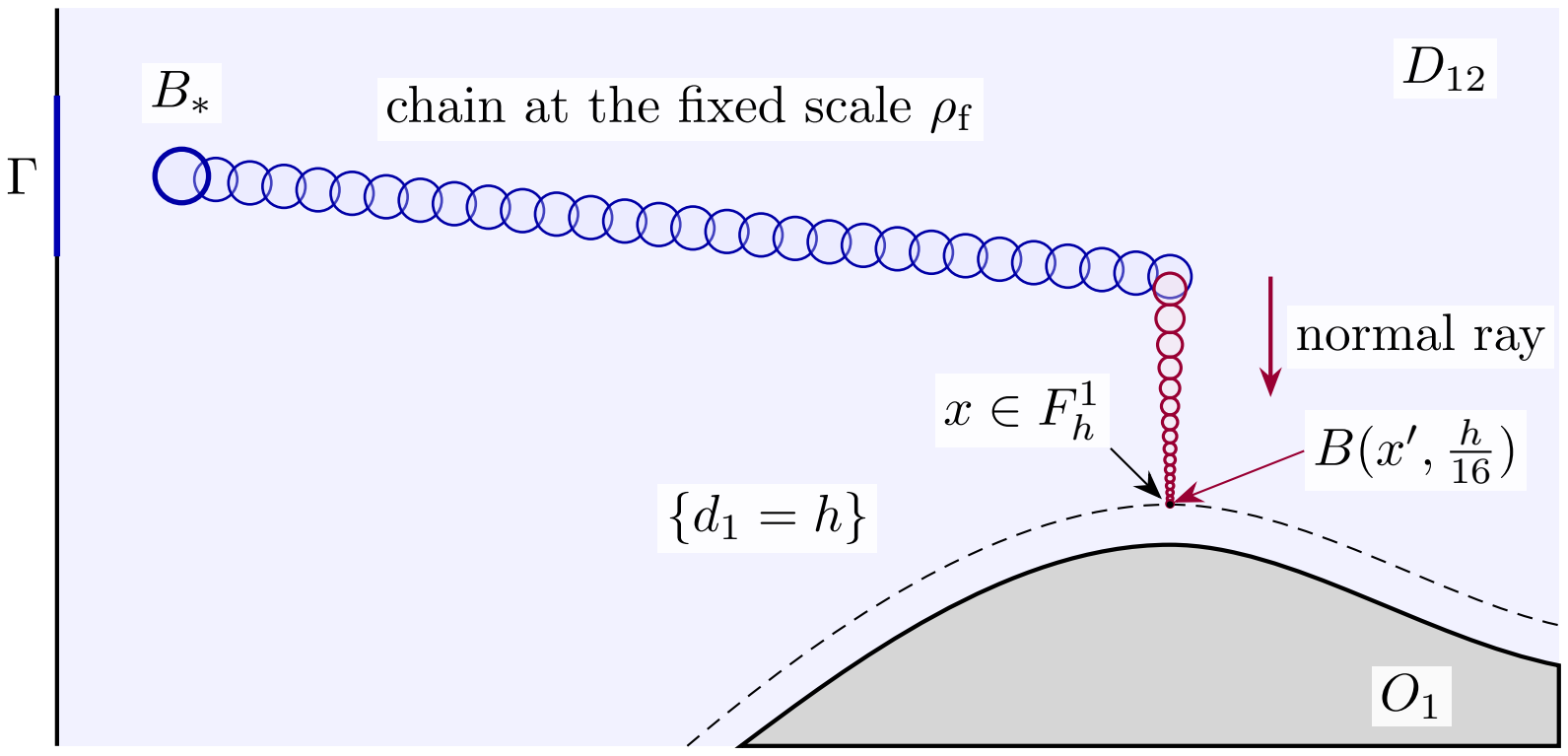
\begin{figure}[htbp]
\centering
\begin{tikzpicture}[
  x=.9cm,y=.9cm,
  >={Stealth[length=2mm]},
  ball/.style={draw=blue!65!black,fill=blue!12,fill opacity=.3,
               draw opacity=1,line width=.5pt},
  ray/.style={draw=purple!80!black,fill=purple!12,fill opacity=.35,
              draw opacity=1,line width=.6pt},
  lab/.style={font=\small,fill=white,fill opacity=.9,text opacity=1,
              inner sep=1.5pt}
]
  \path[fill=blue!5] (0.25,0.25) rectangle (11.45,5.75);
  \draw[thick] (0.25,0.25)--(0.25,5.75);
  \node[lab] at (10.6,5.3) {$D_{12}$};

  \draw[very thick,blue!70!black] (0.25,3.9)--(0.25,5.1);
  \node[lab,anchor=east] at (0.18,4.5) {$\Gam$};

  \path[fill=gray!32,draw=black,thick]
    (5.35,0.25)
    .. controls (6.15,0.85) and (7.35,1.75) .. (8.55,1.75)
    .. controls (9.45,1.75) and (10.45,1.05) .. (11.45,0.85)
    -- (11.45,0.25) -- cycle;
  \draw[thin,densely dashed]
    (4.95,0.25)
    .. controls (5.90,1.05) and (7.25,2.05) .. (8.55,2.05)
    .. controls (9.52,2.05) and (10.55,1.35) .. (11.45,1.15);
  \node[lab] at (10.35,0.62) {$O_1$};
  \node[lab] at (5.55,1.95) {$\{d_1=h\}$};

  \foreach \i in {1,...,29}
    \draw[ball] ({1.18+\i*7.37/29},{4.5-\i*.75/29}) circle (.16);
  \draw[ball,line width=1pt] (1.18,4.5) circle (.20);
  \node[lab] at (1.18,5.12) {$B_*$};
  \node[lab] at (4.9,5.0) {chain at the fixed scale $\rho_{\rm f}$};

  \foreach \i in {0,4,...,60}{
    \pgfmathsetmacro{\raysize}{.3*pow(1.03125,\i)}
    \draw[ray] (8.55,{2.056+\raysize-.3}) circle ({\raysize/16});
  }
  \draw[ray,line width=.9pt] (8.55,2.056) circle (.01875);

  \draw[->,purple!80!black,thick] (9.3,3.75)--(9.3,2.85);
  \node[lab,anchor=west] at (9.42,3.3) {normal ray};
  \node[lab,anchor=west] (bl) at (9.55,2.45) {$B(x',\tfrac{h}{16})$};
  \draw[->,purple!80!black] (bl.west)--(8.575,2.065);

  \fill (8.55,2.05) circle (.65pt);
  \node[lab] (xl) at (7.45,2.75) {$x\in F^1_h$};
  \draw[->,thin] (xl.south east)--(8.49,2.09);
\end{tikzpicture}
\caption{Selected balls in the chain of Lemma~\ref{lem:coreChainsClose},
  in a cropped view near $O_1$. From $B_*$ the chain reaches a fixed
  distance from $O_1$, then follows a normal ray to $B(x',h/16)$.
  The point $x'\in G^h$ is shown close to the outer face.}
\label{fig:chains}
\end{figure}

For $x'\in G^h$, one can join $B_*$ to $B(x',h/16)$ in $D_{12}$ by a chain
of length at most $Ch^{-n}$. When the boundaries are close, their aligned
normals give a chain of length at most $C(1+|\log h|)$
(Figure~\ref{fig:chains}).

\begin{lemma}[Chains to the core: arbitrary pairs]
\label{lem:coreChainsRough}
There is an a priori constant $C_N$ such that for every pair
$O_1,O_2\in\cA$, every $0<h<h_1$, and every $x'\in G^h$ there is a chain in
$D_{12}$ joining $B_*$ to $B(x',h/16)$ of length
\[
 N\le C_N\,h^{-n}.
\]
\end{lemma}

\begin{proof}
For every $z\in G^h$ the ball $B(z,h/4)$ is contained in $D_{12}$: on it
$d_i>h-h/4>0$ for $i=1,2$ and
$\dist(\cdot,\partial\Om)>\delta_\Gam/4-h/4>0$, because $h<h_1\le\delta_\Gam/4$.
The core $G^h$ is open and connected, hence path connected, and it contains
both $x_*\in\mathcal C_\Gam$ and $x'$.  Lemma~\ref{lem:packing}, applied
with $S=G^h$, $\rho=h/16$, and $\mathcal U=D_{12}$, gives a chain in $D_{12}$
of length at most $C_P(h/16)^{-n}$ joining $B(x_*,h/16)$ to $B(x',h/16)$.
It remains to join $B_*=B(x_*,r_*)$ to $B(x_*,h/16)$.  Since
$h/16<r_*$, the concentric balls about $x_*$ of radii
\[
 r_*,\ \tfrac12r_*,\ \ldots,\ 2^{-K}r_*,\ \tfrac1{16}h,
 \qquad K:=\lfloor\log_2(16r_*/h)\rfloor,
\]
form a chain: consecutive radii differ by a factor in $[\tfrac12,1]$, and
all fourfold dilates lie in $4B_*\subset D_{12}$.  It has at most
$2+\log_2(16r_*/h)$ balls.  Concatenating the two chains proves the lemma.
\end{proof}

\begin{lemma}[Chains to the core: close pairs]
\label{lem:coreChainsClose}
There are a priori constants $N_1,S_1>0$ such that for every pair
$O_1,O_2\in\cA$ with $d_H(\partial O_1,\partial O_2)\le d_*$, every
$0<h<h_1$, and every $x'\in G^h$ there is a chain in $D_{12}$ joining $B_*$
to $B(x',h/16)$ of length
\[
 N\le N_1+S_1\log(1/h).
\]
\end{lemma}

\begin{proof}
Write $d:=d_H(\partial O_1,\partial O_2)\le d_*\le h_0/8$ and recall from
Lemma~\ref{lem:relgraph}(i) that $|d_1-d_2|\le d$ and $|b_1-b_2|\le2d$.
Since $x'\in G^h$, we have $d_1(x')>h$, $d_2(x')>h$, and $x'\in\Om_\Gam$.

\smallskip
\noindent\emph{Step 1: a normal ray.}
Put $T:=(h_0-d_1(x'))_+$.  Suppose first that $T>0$, let
$e:=\nabla d_1(x')$, and let $y(t):=x'+te$ for $0\le t\le T$.  By
Lemma~\ref{lem:tube}(i)--(ii),
\[
 d_1(y(t))=d_1(x')+t\le h_0,\qquad \nabla b_1(y(t))=e .
\]
We claim that
\begin{equation}
\label{eq:rayClaim}
 d_2(y(t))\ge h+\tfrac12t\qquad(0\le t\le T).
\end{equation}
Indeed, $|b_2(y(t))|\le|b_1(y(t))|+2d<2h_0$, so the function
$\varphi(t):=b_2(y(t))$ is of class $C^1$ on $[0,T]$, and by
Lemma~\ref{lem:relgraph}(ii)
\[
 \varphi'(t)=\nabla b_2(y(t))\cdot\nabla b_1(y(t))\ge\tfrac12 .
\]
Since $\varphi(0)=d_2(x')>h$, we get $\varphi(t)\ge h+t/2>0$; hence
$y(t)\notin\overline O_2$ and $d_2(y(t))=\varphi(t)$, which is
\eqref{eq:rayClaim}.  Consequently
\[
 \min\{d_1(y(t)),d_2(y(t))\}\ge\tfrac12(h+t),
 \qquad
 \dist(y(t),\partial\Om)\ge d_0-h_0\ge\tfrac34d_0 .
\]
Now put $t_0:=0$ and
\[
 t_{j+1}:=\min\big\{t_j+\tfrac1{32}(h+t_j),\,T\big\},
 \qquad r_j^{\rm ray}:=\tfrac1{16}(h+t_j),
\]
and let $J$ be the first index with $t_J=T$.  The balls
$B(y(t_j),r_j^{\rm ray})$, $0\le j\le J$, satisfy
\[
 B(y(t_j),4r_j^{\rm ray})\subset D_{12},\qquad
 |y(t_{j+1})-y(t_j)|\le\tfrac12r_j^{\rm ray}\le\tfrac12r_{j+1}^{\rm ray},\qquad
 1\le\frac{r_{j+1}^{\rm ray}}{r_j^{\rm ray}}\le\frac{33}{32};
\]
for the first property note that $4r_j^{\rm ray}=(h+t_j)/4$ is smaller than both
$\min\{d_1,d_2\}(y(t_j))$ and $3d_0/4$.  As long as $j<J$ one has
$h+t_j=(33/32)^jh$, and $h+T\le2h_0$; hence
\[
 J\le1+\frac{\log(2h_0/h)}{\log(33/32)} .
\]
Read from $j=J$ down to $j=0$, these balls form a chain in $D_{12}$ joining
$B(y(T),r_J^{\rm ray})$ to $B(x',h/16)$.  If $T=0$ we put $y(T):=x'$, $J:=0$,
$r_0^{\rm ray}:=h/16$, and the chain consists of the single ball $B(x',h/16)$, whose
fourfold dilate lies in $D_{12}$ as in the proof of
Lemma~\ref{lem:coreChainsRough}.

\smallskip
\noindent\emph{Step 2: a chain at a fixed scale.}
Put $y_T:=y(T)$.  In both cases $d_1(y_T)\ge h_0$ and
$\dist(y_T,\partial\Om)>\delta_\Gam/4$.  The set
\[
 S:=\{x\in\Om_\Gam:\ d_1(x)>h_0/2\}
\]
is path connected by Lemma~\ref{lem:cores}(i), applied to $O_1$ with
$a=h_0/2$ and $b=\delta_\Gam/4$, and it contains $y_T$ and $x_*$.  Let
\[
 \rho_{\rm f}:=\tfrac1{64}\min\{h_0,\delta_\Gam\}.
\]
For $z\in S$ the ball $B(z,4\rho_{\rm f})$ is contained in $\Om$, and on it
$d_1>h_0/2-h_0/16>h_0/4$, hence $d_2\ge d_1-d>h_0/4-h_0/8>0$.  Thus
$B(z,4\rho_{\rm f})\subset D_{12}$ for every $z\in S$, and
Lemma~\ref{lem:packing} gives a chain in $D_{12}$ of balls of radius
$\rho_{\rm f}$, of length at most $C_P\rho_{\rm f}^{-n}$, joining
$B(x_*,\rho_{\rm f})$ to $B(y_T,\rho_{\rm f})$.

\smallskip
\noindent\emph{Step 3: concentric connectors.}
Since $\rho_{\rm f}\le r_*$, concentric balls about $x_*$ whose radii
decrease from $r_*$ to $\rho_{\rm f}$ by factors in $[\tfrac12,1]$ join $B_*$
to $B(x_*,\rho_{\rm f})$; their fourfold dilates lie in $4B_*$, and their
number is at most $2+\log_2(r_*/\rho_{\rm f})$.  Similarly, concentric balls
about $y_T$ whose radii change monotonically from $\rho_{\rm f}$ to $r_J^{\rm ray}$
by factors in $[\tfrac12,2]$ join $B(y_T,\rho_{\rm f})$ to $B(y_T,r_J^{\rm ray})$;
their fourfold dilates lie in
$B(y_T,4\max\{\rho_{\rm f},r_J^{\rm ray}\})\subset D_{12}$ by Steps~1 and~2, and
their number is at most $2+|\log_2(\rho_{\rm f}/r_J^{\rm ray})|\le C+C\log(1/h)$,
because $h/16\le r_J^{\rm ray}\le h_0/8$.

\smallskip
Concatenating the connector at $x_*$, the chain of Step~2, the connector at
$y_T$, and the chain of Step~1 gives a chain in $D_{12}$ from $B_*$ to
$B(x',h/16)$ of length at most $N_1+S_1\log(1/h)$.
\end{proof}

\section{Uniform direct estimates and contact regularity}
\label{sec:apriori}

\subsection{Energy bounds}

\begin{lemma}[Uniform Poincar\'e, trace, and Korn constants]
\label{lem:uniformFunctional}
There is an a priori constant $C$ such that, for every $O\in\cA$,
\begin{align}
 \norm{v}_{H^1(D_O)}&\le C\norm{\nabla v}_{L^2(D_O)}
 &&\text{if }v\in H^1(D_O),\ v|_{\partial\Om}=0,
 \label{eq:uniformPoincare}\\
 \norm{v}_{H^1(D_O;\R^n)}&\le C\norm{\varepsilon(v)}_{L^2(D_O)}
 &&\text{if }v\in H^1(D_O;\R^n),\ v|_{\partial\Om}=0.
 \label{eq:uniformKorn}
\end{align}
We use the $H^{1/2}$ norms defined by the boundary charts. The traces
$H^1(D_O)\to H^{1/2}(\partial O)$ and $H^1(D_O)\to H^{1/2}(\partial\Om)$
have operator norms bounded by $C$.
\end{lemma}

\begin{proof}
Consider any sequence of admissible obstacles $O_k$. After passage to a
subsequence, their boundaries converge in Hausdorff distance to a compact
set $S\Subset\Om$. To see the regularity of the limit, fix $p\in S$,
choose $p_k\in\partial O_k$ tending to $p$, and pass to convergent chart
frames. On a smaller fixed cylinder about $p$, (A2) represents the entire
boundary by a single graph with a uniform $C^{2,\alpha_0}$ bound. A finite
cover and Arzel\`a--Ascoli give $C^2$ convergence in these cylinders. Thus
$S$ is a compact embedded $C^2$ hypersurface. In a tube about $S$ the
nearest-point projection restricts, for large $k$, to a diffeomorphism
$\partial O_k\to S$. Indeed, in each smaller chart its restriction is
$C^1$-close to the identity in graph parameters, and the single-graph
description excludes a second sheet over the same point. Compactness
makes these conclusions uniform on $S$.

The resulting normal graphs have heights tending to zero in $C^1(S)$.
Extending each normal displacement by a smooth cutoff in the tube gives
diffeomorphisms $\Phi_k$ of $\Om$ equal to the identity near $\partial\Om$,
with $\Phi_k(S)=\partial O_k$ and $\|\Phi_k-\mathrm{id}\|_{C^1}\to0$.
The material domain $D_{O_k}$ is connected and contains the fixed outer
collar. Hence it is the image under $\Phi_k$ of the component $D$ of
$\Om\setminus S$ containing that collar.

On this fixed connected $C^1$ domain the Poincar\'e and Korn inequalities
hold for functions with zero outer trace. For $w=v\circ\Phi_k$, the chain
rule gives
\[
 |\varepsilon(w)|\le |\varepsilon(v)\circ\Phi_k|
   +\|D\Phi_k-I\|_\infty\,|\nabla v\circ\Phi_k|.
\]
The Jacobians and inverse Jacobians are uniformly bounded. Applying Korn
on $D$, changing variables, and absorbing the last term proves
\eqref{eq:uniformKorn} uniformly along the subsequence. The scalar
inequality follows by the same change of variables. The trace bounds
follow from localization in the uniformly bounded collection of charts
of fixed size. Since every sequence has such a subsequence, all three
bounds hold uniformly on $\cA$.
\end{proof}

\begin{lemma}[Uniform energy estimate]
\label{lem:energy}
There is an a priori constant $C$ such that
\begin{equation}
\label{eq:energyBoundScalar}
 \norm{u}_{H^1(D_O)}\le CM_1
\end{equation}
for every scalar Signorini solution with $O\in\cA$.  The same estimate holds
for the elastic solution, with the vector-valued $H^1$ norm.
\end{lemma}

\begin{proof}
Choose a bounded extension operator
\[
 E:C^{2,\alpha_0}(\partial\Om)\longrightarrow H^1(\Om)
\]
and let $F=Ef$.  Since all obstacles are at distance at least $d_0$ from the
outer boundary, one can choose a fixed cutoff $\chi\in C^\infty(\overline\Om)$
such that $\chi=1$ in a neighborhood of $\partial\Om$ and $\chi=0$ whenever
$\dist(x,\partial\Om)\ge d_0/2$.  The function
\[
        v=\chi F
\]
has trace $f$ on $\partial\Om$ and vanishes near every admissible obstacle.
Thus $v\ge0$ on $\partial O$ in the scalar problem and
$v\cdot\nu_O=0$ on $\partial O$ in elasticity; it is an admissible
competitor in both variational inequalities.  Minimality gives
\[
 \int_{D_O}|\nabla u|^2\,dx
 \le \int_{D_O}|\nabla v|^2\,dx
 \le CM_1^2
\]
in the scalar case. Since $w=u-v$ has zero trace on $\partial\Om$,
Lemma~\ref{lem:uniformFunctional} gives
\[
 \norm{u}_{H^1(D_O)}
 \le \norm{w}_{H^1(D_O)}+\norm{v}_{H^1(D_O)}
 \le C\norm{\nabla w}_{L^2(D_O)}+CM_1
 \le CM_1.
\]

In elasticity, coercivity \eqref{eq:elasticCoercivity} and the same competitor
give $\norm{\varepsilon(u)}_{L^2(D_O)}\le CM_1$. Applying
\eqref{eq:uniformKorn} to $u-v$ gives the displacement bound.
\end{proof}

\begin{lemma}[Scalar maximum bound]
\label{lem:sup}
For the scalar solution,
\begin{equation}
\label{eq:supBound}
 \norm{u}_{L^\infty(D_O)}
 \le \norm{f}_{L^\infty(\partial\Om)}
 \le M_1.
\end{equation}
More precisely,
\[
 \sup_{D_O}u\le\max\{\sup_{\partial\Om}f,0\},
 \qquad
 \inf_{D_O}u\ge\min\{\inf_{\partial\Om}f,0\}.
\]
\end{lemma}

\begin{proof}
Let $M=\max\{\sup_{\partial\Om}f,0\}$ and use
$v=u-(u-M)_+$ as a competitor in \eqref{eq:scalarVI}.  The truncation
$(u-M)_+$ has zero trace on $\partial\Om$, and on $\partial O$ one has
$v=\min\{u,M\}\ge0$, so $v\in\mathcal K_f(O)$.  Therefore
\[
 0\le\int_{D_O}\nabla u\cdot\nabla(v-u)
 =-\int_{\{u>M\}}|\nabla u|^2.
\]
The truncation has zero weak gradient and zero outer trace, so
\eqref{eq:uniformPoincare} gives $u\le M$ a.e. For the lower bound put
$m=\min\{\inf_{\partial\Om}f,0\}$ and use
$v=u+(m-u)_+$.  On $\partial O$, $u\ge0\ge m$, hence the truncation vanishes
and $v$ remains admissible.  The same calculation gives
$\|\nabla(m-u)_+\|_{L^2(D_O)}=0$, and \eqref{eq:uniformPoincare} gives $u\ge m$.
\end{proof}

\subsection{Uniform local contact regularity}
Set $\beta_{\rm sc}=\tfrac12\min\{\alpha_0,1/2\}$. This exponent lies
strictly below the regularity threshold in \cite[Theorem~1 and
Proposition~2.13]{RulandShi}, including when $\alpha_0=1/2$.
For $0<r<h_0$ write
\[
 \mathcal N_r(O)=\{x\in D_O:d_O(x)<r\}.
\]
\begin{proposition}[Uniform scalar $C^{1,\beta_{\rm sc}}$ regularity]
\label{prop:scalarRegularity}
There exist $r_c>0$ and $C_R>0$, depending only on the a priori data, such
that every scalar solution satisfies
\begin{equation}
\label{eq:scalarRegularity}
 \norm{u}_{C^{1,\beta_{\rm sc}}(\overline{\mathcal N_{r_c}(O)})}
 \le C_RM_1.
\end{equation}
The Signorini conditions in \eqref{eq:scalarStrong} consequently hold
pointwise on $\partial O$.
\end{proposition}
\begin{proof}
Fix $p\in\partial O$ and let $y'\mapsto\psi(y')$ be a graph parametrization
from (A2) in orthonormal coordinates tangent to $\partial O$ at $p$.
On a half-ball of fixed radius $r_{\rm chart}>0$, normal coordinates
\[
 \Psi(y',t)=\psi(y')+t\,m_O(\psi(y')), \qquad t\ge0,
\]
give a uniformly $C^{1,\alpha_0}$ bi-Lipschitz chart by (A1)--(A2) and
Lemma~\ref{lem:tube}. Write $G=(D\Psi)^TD\Psi$. Since
$\partial_i\psi$ and $\partial_i(m_O\circ\psi)$ are tangent at $\psi$,
\begin{equation}
 \label{eq:FermiBlock}
 G_{in}=0\ (i<n),\qquad G_{nn}=1,\qquad
 A=\sqrt{\det G}\,G^{-1}.
\end{equation}
Here $A$ is the coefficient matrix of the pulled-back energy,
$A(0)=I$, and $A$ has uniform ellipticity and $C^{0,\alpha_0}$ bounds.

The pullback $U=u\circ\Psi$ minimizes the $A$-energy among local
competitors with nonnegative trace on $t=0$. Extend $U$ and $A$ evenly in
$t$. The mixed entries of $A$ vanish, so reflection preserves the energy
form and the extended coefficients are still $C^{0,\alpha_0}$. For any
admissible local competitor in the full ball, the average of its upper
restriction and its reflected lower restriction is admissible in the
half-ball. Testing the half-ball inequality with this average gives the
full-ball thin obstacle inequality for the even extension. Both the thin obstacle and the forcing term are zero.

After dilation to the unit ball, the coefficient and normalization
hypotheses of \cite[Theorem~1 and Proposition~2.13]{RulandShi} hold.
A fixed reduction of $r_{\rm chart}$ makes the scaled coefficient
oscillation as small as required. Lemmas~\ref{lem:energy}
and~\ref{lem:sup} bound the normalized solution by $CM_1$. The cited
estimate gives $\|U\|_{C^{1,\beta_{\rm sc}}}\le CM_1$ on the closed
upper half of the concentric half-radius ball. Transforming back, choose
$r_c<h_0$ uniformly small enough that this estimate holds throughout
$\overline{D_O}\cap B(p,4r_c)$ for every $p\in\partial O$. Two points
of the closed $r_c$-collar at distance less than $r_c$ then lie in one
such patch, centered at a nearest boundary point of the first. For points
farther apart the gradient sup bound controls the H\"older quotient.
This proves \eqref{eq:scalarRegularity}. The weak Signorini conditions now
hold pointwise by continuity of both traces.
\end{proof}

\begin{hypothesis}[Elastic curved-contact regularity]
\label{hyp:elasticInputs}
For the fixed homogeneous isotropic tensor and the class in
Definition~\ref{def:class}, assume the following uniform estimate.
\begin{enumerate}[label=(E\arabic*)]
\item There exist $0<r_{\rm el}<h_0$, $\beta_{\rm el}\in(0,1)$, and
$C_{\rm el}>0$ depending only on the prescribed class and tensor bounds
such that every elastic Signorini solution satisfies
\[
 \|u\|_{C^{1,\beta_{\rm el}}(\overline{\mathcal N_{r_{\rm el}}(O)};\R^n)}
 \le C_{\rm el}M_1 .
\]
\end{enumerate}
\end{hypothesis}
The same bound holds for $\|\sigma(u)\|_{C^{0,\beta_{\rm el}}}$ by the
constitutive law. In elastic estimates we use the smaller of $r_{\rm el}$
and the scalar collar radius for $r_c$.

Schumann proved H\"older continuity of the displacement gradient for smooth
contact boundaries \cite{Schumann}, and Kinderlehrer obtained local $H^2$
regularity on curved boundaries \cite{KinderlehrerElastic}. Here (E1)
requires one estimate for a moving class with finite $C^{2,\alpha_0}$
regularity. For a flat boundary Andersson treated the three-dimensional
problem \cite{Andersson}. R\"uland and Shi obtained the optimal flat
estimate in general dimensions for $\lambda,\mu>0$ by identifying the
normal-displacement-to-traction operator with a multiple of
$(-\Delta)^{1/2}$ \cite[Theorem~1 and Proposition~2.1]{RulandShiElastic}.
Flattening a curved wall produces variable coefficients and a
position-dependent normal constraint.

\subsection{Interior and boundary continuation for the Lam\'e system}

We use the three-ball inequality of Lin, Nakamura, and Wang
\cite[Theorem~1.1]{LinNakamuraWang} for the static Lam\'e system.
The cited theorem is stated for $\lambda,\mu\in C^{0,1}$ satisfying
\[
 \mu\ge\delta_0>0,\qquad
 \lambda+2\mu\ge\delta_0>0,\qquad
 \norm{\lambda}_{C^{0,1}}+\norm{\mu}_{C^{0,1}}\le M_{\rm L}.
\]
In the present constant-coefficient setting these bounds follow from
\eqref{eq:elasticCoercivity} and the fixed Lam\'e a priori bounds.  The
theorem supplies $\widetilde R\in(0,1)$ such that, whenever a solution is
defined in $B_{R_0}$ and
\[
 0<R_1<R_2<R_3\le R_0\le1,\qquad R_2/R_3<\widetilde R,
\]
there are constants $C$ and $\tau\in(0,1)$, depending only on the coefficient
bounds and radius ratios, for which
\begin{equation}
\label{eq:LNW}
 \int_{B_{R_2}}|v|^2\,dx
 \le C\Big(\int_{B_{R_1}}|v|^2\,dx\Big)^{\tau}
 \Big(\int_{B_{R_3}}|v|^2\,dx\Big)^{1-\tau}.
\end{equation}
Fix $a=\widetilde R/4$. The triples $(as,2as,s)$ satisfy the radius-ratio
condition, and dilation gives the estimate at every scale for constant
coefficients. The strong-ellipticity bound is
\begin{equation}
\label{eq:lameStrongEllipticity}
 \lambda+2\mu
 =\frac{n\lambda+2\mu}{n}+\frac{2(n-1)}{n}\,\mu
 \ge\frac{\kappa_0+2(n-1)\mu_0}{n}>0 .
\end{equation}

\begin{lemma}[Lam\'e microball transport]
\label{lem:lameMicro}
Let $v$ solve the homogeneous Lam\'e system in a region containing the
$s$-neighborhood of a segment from $p$ to $q$ with $|p-q|\le C_0s$, and choose
$M>0$ with $M^2\ge\int|v|^2$ on that region.  Then
\[
 \frac{\int_{B(q,as)}|v|^2\,dx}{M^2}
 \le C\left(\frac{\int_{B(p,as)}|v|^2\,dx}{M^2}\right)^{\alpha},
\]
with $C\ge1$ and $\alpha\in(0,1)$ depending only on $C_0$ and the a priori
data.
\end{lemma}

\begin{proof}
Choose $z_0=p,z_1,\dots,z_L=q$ along the straight segment from $p$ to
$q$ with $|z_{\ell+1}-z_\ell|\le as$ and
$L\le N_{\rm micro}(C_0,a)$; then $B(z_{\ell+1},as)\subset B(z_\ell,2as)$.
Apply \eqref{eq:LNW} at each $z_\ell$ with radii $(as,2as,s)$, bounding
the outer factor by $M^2$: with $b_\ell:=M^{-2}\int_{B(z_\ell,as)}|v|^2$
this gives $b_{\ell+1}\le Cb_\ell^{\tau}$.  Iterating and using
$b_0\le1$ yields $b_L\le Cb_0^{\alpha}$ with $\alpha:=\tau^{N_{\rm micro}}$.
\end{proof}

\begin{proposition}[Lam\'e chain iteration]
\label{prop:lameChain}
Let $B_j=B(x_j,r_j)$, $j=0,\dots,N$, be a chain in an open set
$\mathcal U$, in the sense of Definition~\ref{def:chain}, and let
$v$ solve the homogeneous Lam\'e system in $\mathcal U$ with
\[
 M\ge\norm{v}_{L^2(\bigcup_{j}4B_j)},\qquad M>0 .
\]
Then there are a priori constants $C\ge1$, $c\in(0,1)$, and
$\theta\in(0,1)$ such that
\begin{equation}
\label{eq:lameChainL2}
 \norm{v}_{L^2(B_N)}
 \le CM\left(\frac{\norm{v}_{L^2(B_0)}}{M}\right)^{c\theta^N}.
\end{equation}
Since $\norm{v}_{L^2(B_0)}\le\norm{v}_{H^1(B_0)}$, this also gives
\begin{equation}
\label{eq:lameChain}
 \norm{v}_{L^2(B_N)}
 \le CM\left(\frac{\norm{v}_{H^1(B_0)}}{M}\right)^{c\theta^N}.
\end{equation}
\end{proposition}

\begin{proof}
Taking divergence of the constant-coefficient system gives
$(\lambda+2\mu)\Delta\operatorname{div}v=0$, and applying $\Delta$ to the
system gives $\mu\Delta^2v_i=0$. The components are biharmonic and may
have nonzero Laplacian. We use the system inequality \eqref{eq:LNW}.

For one link set
$s_j:=\min\{r_j,r_{j+1}\}\ge r_j/2$, put $Q_j:=B(x_j,ar_j)$, and cover
$Q_{j+1}$ by $J_0$ balls $B(q_\nu,as_j)$ with $q_\nu\in Q_{j+1}$; the
number $J_0$ is uniform because $r_{j+1}\le2s_j$.  For every covering
center,
\[
 |q_\nu-x_j|\le|x_{j+1}-x_j|+ar_{j+1}\le(\tfrac12+2a)r_j<r_j
\]
since $a<1/4$, so the $s_j$-neighborhood of the segment from $x_j$ to
$q_\nu$ lies in $B(x_j,2r_j)\subset4B_j$, where $v$ solves the Lam\'e system and $\|v\|_{L^2}\le M$.  Since $B(x_j,as_j)\subset Q_j$, we may start the estimate of
Lemma~\ref{lem:lameMicro} in $Q_j$ for each covering center. Summing over
$\nu$ and writing $b_j:=M^{-2}\norm{v}_{L^2(Q_j)}^2$ gives
\[
 b_{j+1}\le Cb_j^{\alpha},
 \qquad\text{hence}\qquad
 b_N\le C^{1/(1-\alpha)}\,b_0^{\alpha^N}.
\]
Cover $B_N$ by a bounded number of balls of radius $ar_N$ with centers
in $B_N$. The $r_N$-neighborhood of each segment from $x_N$ to a covering
center lies in $2B_N$. Lemma~\ref{lem:lameMicro} on these segments gives
$M^{-2}\norm{v}_{L^2(B_N)}^2\le Cb_N^\gamma$ for a fixed
$\gamma\in(0,1)$. Taking square roots and using
$\norm{v}_{L^2(B(x_0,ar_0))}\le\norm{v}_{L^2(B_0)}$ proves
\eqref{eq:lameChainL2} with $\theta=\alpha$ and $c=\gamma$;
\eqref{eq:lameChain} follows.
\end{proof}

\begin{proposition}[Static Lam\'e Cauchy stability]
\label{prop:lameCauchy}
Let $u_1,u_2$ be the elastic Signorini solutions of an
admissible pair with a common datum, let $w=u_1-u_2$ on $D_{12}$, and let
$\eps_{\rm el}=\norm{\sigma(w)\nu_\Omega}_{L^2(\Gam)}$ be the measured traction
discrepancy.  Then there are a priori constants $C\ge1$ and
$\vartheta_{\rm el}\in(0,1)$ such that
\begin{equation}
\label{eq:lameCauchy}
 \norm{w}_{H^1(B_*)}\le CM_1
 \left(\frac{\eps_{\rm el}}{CM_1}\right)^{\vartheta_{\rm el}} .
\end{equation}
\end{proposition}

\begin{proof}
We extend across the measured boundary and correct the resulting source,
as in the extension argument of \cite{ARRV}. We then use \eqref{eq:LNW}.

\smallskip
\noindent\emph{Step 1: the difference near the fixed boundary.}
In the collar $\mathcal C_0$ of \eqref{eq:collar} both $u_i$ solve the
constant-coefficient Lam\'e system with the datum $f\in C^{2,\alpha_0}$ on
the $C^{2,\alpha_0}$ boundary $\partial\Om$.  By boundary regularity for
strongly elliptic systems with Dirichlet data \cite{ADN}, the $u_i$ are of
class $C^2$ up to $\partial\Om$ in $\mathcal C_0$.  Hence $w$ is $C^1$ up to
$\partial\Om$ there, $w=0$ on $\partial\Om$, the traction
$t_w:=\sigma(w)\nu_\Omega$ is a continuous function on $\partial\Om$, and
Lemma~\ref{lem:energy} gives, with an a priori constant $C_{\rm e}\ge1$,
\[
 \norm{w}_{H^1(D_{12})}\le M:=C_{\rm e}M_1 .
\]
Let $\mathcal B$ be a ball with $\mathcal B\cap\Om\subset\mathcal C_0$.  For
$\phi\in C_c^\infty(\mathcal B;\R^n)$ the divergence theorem in $\Om$,
applied to the vector field $\sigma(w)\phi$ and using
$\operatorname{div}\sigma(w)=0$ and the symmetry of $\sigma(w)$, gives
\begin{equation}
\label{eq:lameGreen}
 \int_{\mathcal B\cap\Om}\sigma(w):\varepsilon(\phi)\,dx
 =\int_{\mathcal B\cap\partial\Om}t_w\cdot\phi\,dS .
\end{equation}
Extending $\phi\in H^1_0(\mathcal B;\R^n)$ by zero before taking its trace
on $\partial\Om$, density and the trace theorem extend \eqref{eq:lameGreen}
to all such tests.

\smallskip
\noindent\emph{Step 2: zero extension.}
Let $\widetilde R\in(0,1)$ be the constant in \eqref{eq:LNW}, put
$q_s:=\xi_*-s\,\nu_\Omega(\xi_*)$ for $|s|<r_{\partial\Om}$, and fix
\[
 R_3:=\tfrac14\delta_\Gam,\qquad R_2:=\tfrac12\widetilde R\,R_3,\qquad
 R_1:=\tfrac14R_2,\qquad
 \mathcal B:=B(q_{-R_2/2},R_3).
\]
The center $q_{-R_2/2}=\xi_*+\tfrac12R_2\,\nu_\Omega(\xi_*)$ lies outside
$\overline\Om$, at distance $\tfrac12R_2$ from it; thus
$B(q_{-R_2/2},R_1)\cap\overline\Om=\emptyset$.  Moreover
$\tfrac12R_2+R_3<\delta_\Gam/2$, so that
\[
 \mathcal B\cap\partial\Om\subset B(\xi_*,\delta_\Gam)\cap\partial\Om\subset\Gam,
 \qquad
 \mathcal B\cap\Om\subset\{x\in\Om:\dist(x,\partial\Om)<\delta_\Gam/2\}
 \subset\mathcal C_0 .
\]
Define $\widetilde w:=w$ on $\mathcal B\cap\Om$ and $\widetilde w:=0$ on
$\mathcal B\setminus\Om$.  Because $w$ is $C^1$ up to $\partial\Om$ in
$\mathcal B\cap\overline\Om$ and vanishes on $\partial\Om$, the function
$\widetilde w$ is Lipschitz on $\mathcal B$; in particular
$\widetilde w\in H^1(\mathcal B;\R^n)$, with
$\norm{\widetilde w}_{H^1(\mathcal B)}=\norm{w}_{H^1(\mathcal B\cap\Om)}\le M$.
By \eqref{eq:lameGreen}, for every $\phi\in H^1_0(\mathcal B;\R^n)$,
\[
 \int_{\mathcal B}\sigma(\widetilde w):\varepsilon(\phi)\,dx
 =\ell(\phi):=\int_{\mathcal B\cap\partial\Om}t_w\cdot\phi\,dS,
 \qquad
 |\ell(\phi)|\le\norm{t_w}_{L^2(\Gam)}\norm{\phi}_{L^2(\mathcal B\cap\partial\Om)}
 \le C\eps_{\rm el}\norm{\phi}_{H^1(\mathcal B)} .
\]

\smallskip
\noindent\emph{Step 3: correction.}
By \eqref{eq:elasticCoercivity}, Korn's inequality
$\norm{\nabla z}_{L^2(\mathcal B)}^2\le2\norm{\varepsilon(z)}_{L^2(\mathcal B)}^2$
on $H^1_0(\mathcal B;\R^n)$, and Poincar\'e's inequality, the bilinear form
$(z,\phi)\mapsto\int_{\mathcal B}\sigma(z):\varepsilon(\phi)\,dx$ is bounded
and coercive on $H^1_0(\mathcal B;\R^n)$.  The Lax--Milgram theorem gives
$z\in H^1_0(\mathcal B;\R^n)$ with
\[
 \int_{\mathcal B}\sigma(z):\varepsilon(\phi)\,dx=\ell(\phi)
 \quad\text{for all }\phi\in H^1_0(\mathcal B;\R^n),
 \qquad \norm{z}_{H^1(\mathcal B)}\le C\eps_{\rm el}.
\]
Then $v:=\widetilde w-z\in H^1(\mathcal B;\R^n)$ is a weak solution of the
homogeneous Lam\'e system in $\mathcal B$, and $v=-z$ on
$B(q_{-R_2/2},R_1)\subset\mathcal B\setminus\overline\Om$.

\smallskip
\noindent\emph{Step 4: three balls.}
Since $R_2/R_3=\widetilde R/2<\widetilde R$, the inequality \eqref{eq:LNW},
centered at $q_{-R_2/2}$, applies to $v$ with the radii $R_1<R_2<R_3$:
\[
 \int_{B(q_{-R_2/2},R_2)}|v|^2\,dx
 \le C\Big(\int_{B(q_{-R_2/2},R_1)}|z|^2\,dx\Big)^{\tau}
 \Big(\int_{\mathcal B}|v|^2\,dx\Big)^{1-\tau}
 \le C\,\eps_{\rm el}^{2\tau}\,(M+\eps_{\rm el})^{2(1-\tau)} .
\]
Hence, if $\eps_{\rm el}\le M$,
\[
 \norm{w}_{L^2(B(q_{-R_2/2},R_2)\cap\Om)}
 \le\norm{v}_{L^2(B(q_{-R_2/2},R_2))}+\norm{z}_{L^2(\mathcal B)}
 \le CM^{1-\tau}\eps_{\rm el}^{\tau}.
\]
For $0<s<r_{\partial\Om}$ the point $q_s$ lies in $\Om$ and
$\dist(q_s,\partial\Om)=s$.  With $s_0:=R_2/4$ we have
$|q_{s_0}-q_{-R_2/2}|=\tfrac34R_2$, hence
\[
 B(q_{s_0},s_0/2)\subset B(q_{-R_2/2},R_2)\cap\Om,
 \qquad
 \norm{w}_{L^2(B(q_{s_0},s_0/16))}\le CM^{1-\tau}\eps_{\rm el}^{\tau}.
\]

\smallskip
\noindent\emph{Step 5: transport to $B_*$.}
The points $q_{s_0}$ and $x_*=q_{3\delta_\Gam/8}$ lie on the same inward
normal segment, and $s_0<3\delta_\Gam/8$.  Put
$s_{k+1}:=\tfrac{33}{32}s_k$ as long as this is smaller than
$3\delta_\Gam/8$, and let the last value be $s_K:=3\delta_\Gam/8$; then
$K\le1+\log(12/\widetilde R)/\log(33/32)$ is an a priori number.  The balls
$B(q_{s_k},s_k/16)$, $0\le k\le K$, form a chain in $\mathcal C_0$:
consecutive centers are at distance at most $s_k/32$, consecutive radii
differ by a factor in $[1,\tfrac{33}{32}]$, and
\[
 B(q_{s_k},s_k/4)\subset
 \{x\in\Om:\ \tfrac34s_k<\dist(x,\partial\Om)<\tfrac54s_k\}
 \subset\mathcal C_0,
\]
because $\tfrac54s_k\le\tfrac{15}{32}\delta_\Gam<d_0/2$.  One more
concentric ball, $2B_*=B(x_*,\delta_\Gam/32)$, may be appended: its radius is
$\tfrac43$ times that of the last ball $B(x_*,3\delta_\Gam/128)$, and its
fourfold dilate $B(x_*,\delta_\Gam/8)$ lies in $\mathcal C_0$.  Since $w$
solves the homogeneous Lam\'e system in $\mathcal C_0\subset D_{12}$,
Proposition~\ref{prop:lameChain}, in its $L^2$-start form
\eqref{eq:lameChainL2}, yields
\[
 \norm{w}_{L^2(2B_*)}
 \le CM\left(\frac{\norm{w}_{L^2(B(q_{s_0},s_0/16))}}{M}\right)^{c\theta^{K+1}}
 \le CM\left(\frac{\eps_{\rm el}}{M}\right)^{\vartheta_{\rm el}},
 \qquad \vartheta_{\rm el}:=\tau c\,\theta^{K+1}.
\]
Finally, the interior Caccioppoli inequality for the Lam\'e system --- test
the equation with $\zeta^2w$, where $\zeta\in C_c^\infty(2B_*)$ equals $1$ on
$B_*$, and use \eqref{eq:elasticCoercivity} and Korn's inequality for
$\zeta w\in H^1_0(2B_*;\R^n)$ --- gives
$\norm{w}_{H^1(B_*)}\le C\norm{w}_{L^2(2B_*)}$.  Since $M=C_{\rm e}M_1$ and
$\eps_{\rm el}/M\le1$, this is \eqref{eq:lameCauchy}. For $\eps_{\rm el}>M$ the bound $\norm{w}_{H^1(B_*)}\le M$ gives the same estimate after increasing $C$.
\end{proof}

\begin{corollary}[Uniform inner $C^{1,\beta}$ bounds]
\label{cor:innerC1}
Let
\[
 K_O:=\{x\in\overline{D_O}:\dist(x,\partial\Omega)\ge d_0/2\}.
\]
There is an a priori constant $C_I$ such that every scalar solution satisfies
\begin{equation}
\label{eq:innerC1}
 \|u\|_{C^{1,\beta_{\rm sc}}(K_O)}\le C_I M_1.
\end{equation}
Under Hypothesis~\ref{hyp:elasticInputs}(E1), the analogous estimate holds for
elastic displacement with exponent $\beta_{\rm el}$, and the stress is
uniformly $C^{0,\beta_{\rm el}}$ on $K_O$.
\end{corollary}

\begin{proof}
On the collar of width $r_c$ apply Proposition~\ref{prop:scalarRegularity}
in the scalar case and (E1) in elasticity. Points of $K_O$ with
$d_O(x)\ge r_c/2$ lie a fixed distance from both boundaries. Interior
estimates on fixed-radius balls about these points and Lemma~\ref{lem:energy}
give the same local $C^{1,\beta}$ bound there, with the respective exponent.
All sufficiently close pairs lie in the collar or in a common interior ball.
For pairs separated by at least a fixed distance the sup bounds control the
H\"older quotients. In elasticity the stress estimate again follows from
the constitutive law.
\end{proof}

\section{The wall lemma}
\label{sec:wall}

On a Signorini boundary the scalar work $u\,\partial_{\nu_O}u$ vanishes
by complementarity \cite{DLLOZ}. We estimate this product on the parallel
surfaces of Subsection~\ref{subsec:retraction}. Regularized boundaries also
enter the energy argument for homogeneous boundary conditions in
\cite[Proposition~3.1]{ABRV}.

\begin{lemma}[Scalar wall estimate]
\label{lem:wallScalar}
Let $u$ solve the scalar Signorini problem for $O\in\cA$. For
$0<h<\min\{h_0,r_c\}$ and $x\in\Sigma_h(O)$, put $p=\pi_O(x)$ and
$e=\nu_O(p)=-m_O(p)=-\nabla d_O(x)$. Then
\[
 |u(x)\,\partial_e u(x)|\le CM_1^2h .
\]
For every measurable $\mathcal S\subset\Sigma_h(O)$,
\begin{equation}
\label{eq:wallIntegrated}
 \int_{\mathcal S}|u\,\partial_e u|\,d\HH\le C_WM_1^2h .
\end{equation}
\end{lemma}

\begin{proof}
Choose $R_0>0$ uniformly small enough that each ball $B(p,2R_0)$ centered
on $\partial O$ lies in a boundary chart and its material side lies in the
closed contact collar.
The uniform graph bounds give paths from $p$ to
$z\in B(p,R_0)\cap\overline{D_O}$ of length at most $C|z-p|$
within that collar, by taking straight segments in flattened coordinates.
Thus, with $L=CM_1$, Proposition~\ref{prop:scalarRegularity} and
Lemma~\ref{lem:sup} give
\[
 |u(z)-u(p)|\le L|z-p|,\qquad \|\nabla u\|_{L^\infty(\mathcal N_{r_c}(O))}
 \le L,\qquad \|u\|_{L^\infty(D_O)}\le L .
\]
For $h\ge R_0/8$ these sup bounds suffice. Let $h<R_0/8$ and put
$a=u(p)\ge0$. If $a\le16Lh$, then $|u(x)|\le17Lh$, which proves
the pointwise estimate in this case.

If $a>16Lh$, set $R=\min\{R_0,a/(2L)\}$. Then $R>8h$ and
$u\ge a/2$ on $\partial O\cap B(p,R)$. Complementarity gives the
homogeneous Neumann condition on that patch. Local boundary regularity
for weak solutions of the conormal problem gives $u\in C^{2,\alpha_0}$
up to each smaller patch. Indeed, take $k=1$, constant exponent
$\alpha_0$, the identity coefficient matrix and zero forcing and conormal
data in \cite[Corollary~1.5]{Vita}. The local boundary Schauder estimate
\cite[Chapter~6]{GT}, applied
to $u-a$ after dilation by $R$, gives
\[
 \sup_{D_O\cap B(p,R/2)} |D^2u|
 \le CR^{-2}\sup_{D_O\cap B(p,R)}|u-a|
 \le CL/R .
\]
The scaled boundary graphs have uniform $C^{2,\alpha_0}$ bounds by (A2),
and the unit normal has uniform scaled $C^{1,\alpha_0}$ bounds. These
are the chart and oblique-derivative bounds in the local estimate.
Since $\partial_e u(p)=0$, integration on the segment from $p$ to
$x=p-he$ gives $|\partial_e u(x)|\le CLh/R$. Also $|u(x)|\le a+Lh$,
and $a/R=\max\{a/R_0,2L\}\le C L$. Multiplication gives
$|u(x)\partial_e u(x)|\le CL^2h$. The area estimate of
Lemma~\ref{lem:tube} proves \eqref{eq:wallIntegrated}.
\end{proof}

\begin{remark}
For scalar stability, the contact regularity in
Proposition~\ref{prop:scalarRegularity} supplies the bounded gradient and
the pointwise Signorini conditions. The exponent $\beta_{\rm sc}$ does
not enter the power of $h$ or the scalar stability rates.

The order $h$ in the absolute pointwise estimate occurs already for
strictly negative exterior data. The solution then vanishes on the inner
boundary by Remark~\ref{rem:signDefinite}, and the strong maximum principle
and Hopf lemma give $b=\partial_e u(p)>0$. Thus
$u(p-he)\partial_e u(p-he)=-hb^2+o(h)$.
\end{remark}
\begin{lemma}[Elastic wall estimate]
\label{lem:wallElastic}
Assume Hypothesis~\ref{hyp:elasticInputs}(E1). Let $u$ solve the elastic
Signorini problem for $O$, with the common
homogeneous tensor satisfying \eqref{eq:elasticCoercivity}.  For every
$0<h<\min\{h_0,r_c\}$ and every $x\in\Sigma_h(O)$, with $p$ and $e$ as
in Lemma~\ref{lem:wallScalar},
\begin{equation}
\label{eq:elasticWallPoint}
 \abs{\big(\sigma(u)(x)e\big)\cdot u(x)}
 \le CM_1^2h^{\beta_{\rm el}}.
\end{equation}
Consequently, for every measurable $\mathcal S\subset\Sigma_h(O)$,
\begin{equation}
\label{eq:elasticWallInt}
 \abs{\int_{\mathcal S}\big(\sigma(u)e\big)\cdot u\,d\HH}
 \le CM_1^2h^{\beta_{\rm el}}.
\end{equation}
\end{lemma}

\begin{proof}
At $p$, write
\[
 \sigma(u)(p)e=t_n(p)e+t_\tau(p).
\]
The frictionless Signorini conditions give
$t_\tau(p)=0$ and
$t_n(p)(u(p)\cdot e)=0$, hence
\[
        \big(\sigma(u)(p)e\big)\cdot u(p)=0.
\]
Add and subtract this term:
\begin{align*}
 \big(\sigma(u)(x)e\big)\cdot u(x)
 &=\big(\sigma(u)(p)e\big)\cdot
   \big(u(x)-u(p)\big)\\
 &\quad+\big((\sigma(u)(x)-\sigma(u)(p))e\big)
       \cdot u(x).
\end{align*}
Hypothesis~\ref{hyp:elasticInputs}(E1) gives
\[
 |u(x)-u(p)|\le CM_1h,
 \qquad
 |\sigma(u)(x)-\sigma(u)(p)|
 \le CM_1h^{\beta_{\rm el}},
\]
and also uniform bounds for $u$ and $\sigma(u)$.  Therefore the first
term is $O(M_1^2h)$ and the second is
$O(M_1^2h^{\beta_{\rm el}})$.  Since
$\beta_{\rm el}\le1$, \eqref{eq:elasticWallPoint} follows.  The integrated
estimate follows from Lemma~\ref{lem:tube}.
\end{proof}

\section{Energy identity on the retracted region}
\label{sec:power}

Let $O_1,O_2\in\cA$ be an admissible pair. For a common datum, let $u_1,u_2$
be the corresponding solutions and set
\[
 w:=u_1-u_2\qquad\text{on }D_{12}.
\]
Use the region $U_h$ and faces $F^1_h,F^2_h$ of
Subsection~\ref{subsec:retraction}, and put
\begin{equation}
\label{eq:htwo}
 h_2:=\min\{h_1,r_c\},
\end{equation}
where $r_c$ is the scalar or elastic contact-collar radius, as appropriate.
For $0<h<h_2$ the wall estimates apply on both $\Sigma^1_h$ and $\Sigma^2_h$.

\begin{proposition}[Gauss--Green identity]
\label{prop:GG}
Let $0<h<h_1$.  In the scalar problem,
\begin{equation}
\label{eq:GGscalar}
 \int_{U_h}|\nabla u_2|^2\,dx
 =
 \int_{F^1_h}u_2\,\partial_{m_1}u_2\,d\HH
 +
 \int_{F^2_h}u_2\,\partial_{-m_2}u_2\,d\HH.
\end{equation}
In elasticity,
\begin{equation}
\label{eq:GGelastic}
 \int_{U_h}\sigma(u_2):\varepsilon(u_2)\,dx
 =
 \int_{F^1_h}\big(\sigma(u_2)m_1\big)\cdot u_2\,d\HH
 +
 \int_{F^2_h}\big(\sigma(u_2)(-m_2)\big)
 \cdot u_2\,d\HH.
\end{equation}
\end{proposition}

\begin{proof}
By Lemma~\ref{lem:slice}(i), $\overline{U_h}$ is a compact subset of
$D_{O_2}$, where $u_2$ is smooth. Choose $\chi\in C_c^\infty(D_{O_2})$
equal to $1$ in a neighborhood of $\overline{U_h}$.

In the scalar case apply the Gauss--Green formula for sets of finite
perimeter to the field $F=\chi\,u_2\nabla u_2\in C^1_c(\R^n;\R^n)$.  Since
\[
 \operatorname{div}F=|\nabla u_2|^2+u_2\Delta u_2=|\nabla u_2|^2
 \qquad\text{in }U_h,
\]
we obtain
\[
 \int_{U_h}|\nabla u_2|^2\,dx
 =\int_{\partial^*U_h}u_2\nabla u_2\cdot\nu_{U_h}\,d\HH.
\]
Lemma~\ref{lem:slice}(iii)--(v) gives the two boundary pieces and their
normals, which proves \eqref{eq:GGscalar}.

In elasticity use the vector field whose $j$th component is
$F_j=\chi\sum_i\sigma_{ij}(u_2)(u_2)_i$.  Symmetry of the stress tensor and the
equilibrium equation give, in $U_h$,
\[
 \operatorname{div}F=\sigma(u_2):\nabla u_2
 =\sigma(u_2):\varepsilon(u_2).
\]
The Gauss--Green formula \cite{Maggi} and Lemma~\ref{lem:slice} now give
\eqref{eq:GGelastic}.
\end{proof}

\subsection{The outer face}
For $0<h<h_1$ define
\begin{equation}
\label{eq:etaDef}
 \eta(h):=\sup_{x\in F^1_h}
 \left(|w(x)|+|\nabla w(x)|\right),
\end{equation}
with $\eta(h):=0$ if $F^1_h=\emptyset$. By Lemma~\ref{lem:slice}(iv),
$d_1=h$ and $d_2>h$ on $F^1_h$, so $w$ is smooth near each point of
this face.

\begin{lemma}[Scalar boundary power on the outer face]
\label{lem:farScalar}
There is an a priori constant $C$ such that, for $0<h<h_2$,
\begin{equation}
\label{eq:farScalarPoint}
 u_2\,\partial_{m_1}u_2
 \le CM_1^2h+CM_1\big(|w|+|\nabla w|\big)
 \qquad\text{on }F^1_h.
\end{equation}
Consequently,
\begin{equation}
\label{eq:farScalarInt}
 \int_{F^1_h}u_2\,\partial_{m_1}u_2\,d\HH
 \le CA_0M_1^2h+CA_0M_1\eta(h).
\end{equation}
\end{lemma}

\begin{proof}
Let $x\in F^1_h$ and $m:=m_1(x)$.  At the interior point $x$ we have the
difference identity
\begin{align*}
 u_2\partial_{m}u_2-u_1\partial_{m}u_1
 &=(u_2-u_1)\partial_{m}u_2
   +u_1\partial_{m}(u_2-u_1)\notag\\
 &=-w\,\partial_{m}u_2-u_1\,\partial_{m}w.
\end{align*}
Since $x\in\Sigma_h(O_1)$ and $-m=-\nabla d_1(x)$, the two-sided estimate of
Lemma~\ref{lem:wallScalar}, applied to the solution $u_1$ and its own
obstacle $O_1$, gives
$|u_1(x)\,\partial_{m}u_1(x)|\le CM_1^2h$.  Lemma~\ref{lem:sup}
gives $|u_1(x)|\le M_1$, and Corollary~\ref{cor:innerC1}, applied to $u_2$,
gives $|\nabla u_2(x)|\le C_IM_1$, because
$x\in K_{O_2}$ by Lemma~\ref{lem:slice}(i).  Therefore
\[
 u_2\partial_{m}u_2
 \le CM_1^2h+CM_1\bigl(|w|+|\nabla w|\bigr)
 \qquad\text{at }x,
\]
which is \eqref{eq:farScalarPoint}.  The integrated bound follows from
$F^1_h\subset\Sigma^1_h$ and Lemma~\ref{lem:tube}(iv).
\end{proof}

\begin{lemma}[Elastic boundary power on the outer face]
\label{lem:farElastic}
Assume Hypothesis~\ref{hyp:elasticInputs}(E1).  For the common tensor in
\eqref{eq:elasticCoercivity} and $0<h<h_2$,
\begin{equation}
\label{eq:farElasticInt}
 \abs{\int_{F^1_h}\big(\sigma(u_2)m_1\big)\cdot u_2\,d\HH}
 \le CA_0M_1^2h^{\beta_{\rm el}}+CA_0M_1\eta(h),
\end{equation}
where $\eta(h)$ is defined by \eqref{eq:etaDef} for the elastic difference
$w=u_1-u_2$.
\end{lemma}

\begin{proof}
At $x\in F^1_h$ let $m=m_1(x)$. By linearity of the common tensor,
\[
 (\sigma(u_2)m)\cdot u_2-(\sigma(u_1)m)\cdot u_1
 =-(\sigma(u_2)m)\cdot w-(\sigma(w)m)\cdot u_1 .
\]
Corollary~\ref{cor:innerC1} bounds the right-hand side in absolute value by
$CM_1(|w|+|\nabla w|)$. The point $x$ lies on $\Sigma_h(O_1)$, so
Lemma~\ref{lem:wallElastic} gives
$|(\sigma(u_1)m)\cdot u_1|\le CM_1^2h^{\beta_{\rm el}}$.
Integration and the area bound in Lemma~\ref{lem:tube} prove
\eqref{eq:farElasticInt}.
\end{proof}

\begin{proposition}[Retracted energy upper bounds]
\label{prop:upperEnergy}
Let $0<h<h_2$.  For the scalar problem,
\begin{equation}
\label{eq:upperEnergyScalar}
 \int_{U_h}|\nabla u_2|^2\,dx
 \le C M_1^2h+CA_0M_1\eta(h).
\end{equation}
For elasticity, under Hypothesis~\ref{hyp:elasticInputs}(E1),
\begin{equation}
\label{eq:upperEnergyElastic}
 \int_{U_h}|\varepsilon(u_2)|^2\,dx
 \le C M_1^2h^{\beta_{\rm el}}+CA_0M_1\eta(h).
\end{equation}
\end{proposition}

\begin{proof}
In the scalar case use \eqref{eq:GGscalar}.  On the wall
$F^2_h\subset\Sigma_h(O_2)$ the integrand is $u_2\,\partial_e u_2$ with
$e=-m_2=-\nabla d_2$, so \eqref{eq:wallIntegrated} bounds the wall integral
by $C_WM_1^2h$; the outer face is controlled by
\eqref{eq:farScalarInt}.  In elasticity use
\eqref{eq:GGelastic}, \eqref{eq:elasticWallInt} on the wall,
\eqref{eq:farElasticInt} on the outer face, and the coercivity in
\eqref{eq:elasticCoercivity}.
\end{proof}

\section{Quantitative continuation to the outer face}
\label{sec:continuation}

The boundary Cauchy estimate controls $w$ in the fixed ball $B_*$ near
$\Gam$. The chains of Section~\ref{sec:geometry} propagate this bound to
the face $F^1_h$.

\subsection{Boundary Cauchy stability}

\begin{lemma}[Smallness in a fixed reference ball]
\label{lem:boundaryCauchy}
Let $w$ be harmonic in the collar $\mathcal C_0$ of \eqref{eq:collar}, with
$w=0$ on $\partial\Om$ and
\[
 \norm{\partial_{\nu_\Omega}w}_{L^2(\Gam)}\le\eps,
 \qquad
 \norm{w}_{H^1(\mathcal C_0)}\le M.
\]
There exist $C>0$ and $\vartheta_0\in(0,1)$, depending only on the fixed
outer geometry, on $\Gam$, and on $d_0$, such that
\begin{equation}
\label{eq:boundaryCauchy}
 \norm{w}_{H^1(B_*)}
 \le C M^{1-\vartheta_0}\eps^{\vartheta_0}
\end{equation}
whenever $0<\eps<M$.
\end{lemma}

\begin{proof}
Choose a relatively open patch $\xi_*\in\Sigma\Subset\Gam$ and a fixed
connected Lipschitz domain $\mathcal D_{\rm sc}\subset\mathcal C_0$ whose
boundary agrees with $\partial\Om$ near $\overline\Sigma$. On $\Sigma$
the Dirichlet trace vanishes, and
\[
 \|\partial_{\nu_\Omega}w\|_{H^{-1/2}(\Sigma)}
 \le C\|\partial_{\nu_\Omega}w\|_{L^2(\Gam)}\le C\eps .
\]
For small fixed $s>0$ take
$\omega_*=B(\xi_*-s\nu_\Omega(\xi_*),s/4)\Subset\mathcal D_{\rm sc}$.
Its distance from $\partial\mathcal D_{\rm sc}$ is positive, and its
distance from $\xi_*$ is less than the fixed observation radius in
\cite[(1.34)]{ARRV} upon decreasing $s$. With the interior clearance
parameter in \cite[(1.33)]{ARRV} chosen sufficiently small, the interior
Cauchy estimate \cite[Theorem~1.7]{ARRV} gives
\[
 \|w\|_{L^2(\omega_*)}\le C M^{1-\vartheta}\eps^{\vartheta},
 \qquad 0<\vartheta<1,
\]
since $\|w\|_{L^2(\mathcal D_{\rm sc})}\le M$ and $\eps<M$.
A fixed compact path in the connected collar joins the centers of
$\omega_*$ and $B_*$. Use a fixed finite chain along it, starting
with a ball in $\omega_*$ and ending at $B_*$, and apply
\eqref{eq:chainL2}. A concentric three-ball estimate on $B_*,2B_*,4B_*$
extends the resulting bound to $2B_*$. The fixed-radius Caccioppoli
inequality $\|w\|_{H^1(B_*)}\le C\|w\|_{L^2(2B_*)}$ proves
\eqref{eq:boundaryCauchy}.
\end{proof}

\subsection{Iteration along a ball chain}

\begin{lemma}[Three-ball iteration]
\label{lem:chainIteration}
Let $v$ be harmonic in an open set $\mathcal U$, let $B_j=B(x_j,r_j)$,
$j=0,\ldots,N$, be a chain in $\mathcal U$ in the sense of
Definition~\ref{def:chain}, and assume
\[
 \norm{v}_{L^2(\cup_j4B_j)}\le M,\qquad M>0.
\]
Then there exist constants $C\ge1$ and $c,\theta\in(0,1)$, depending only on
$n$, such that
\begin{equation}
\label{eq:chainL2}
 \norm{v}_{L^2(B_N)}
 \le C M\left(\frac{\norm{v}_{L^2(B_0)}}{M}\right)^{c\theta^N}.
\end{equation}
In particular,
\begin{equation}
\label{eq:chainIteration}
 \norm{v}_{L^2(B_N)}
 \le C M\left(\frac{\norm{v}_{H^1(B_0)}}{M}\right)^{c\theta^N}.
\end{equation}
\end{lemma}

\begin{proof}
For a function $v$ that is harmonic in $B(x,4r)$ and square integrable
there, the three-ball inequality with the radii $r<\tfrac52r<4r$ reads
\begin{equation}
\label{eq:threeball}
 \norm{v}_{L^2(B(x,5r/2))}
 \le C_3
 \norm{v}_{L^2(B(x,r))}^{\theta}
 \norm{v}_{L^2(B(x,4r))}^{1-\theta},
\end{equation}
with $C_3\ge1$ and $\theta\in(0,1)$ depending only on $n$; see, for example,
\cite[Theorem~1.10]{ARRV}, applied with outer radii increasing to $4r$.  By
Definition~\ref{def:chain},
\[
 B_{j+1}\subset B\big(x_j,\tfrac12r_j+2r_j\big)=B\big(x_j,\tfrac52r_j\big),
 \qquad B(x_j,4r_j)\subset\mathcal U .
\]
Put $a_j:=M^{-1}\norm{v}_{L^2(B_j)}\le1$.  Applying \eqref{eq:threeball} at
$x_j$ with $r=r_j$ and dividing by $M$ gives
\[
 a_{j+1}\le C_3a_j^{\theta},
\]
and by induction
\[
 a_N\le
 C_3^{1+\theta+\cdots+\theta^{N-1}}a_0^{\theta^N}
 \le C_3^{1/(1-\theta)}a_0^{\theta^N}.
\]
Since $a_0\le1$, this proves \eqref{eq:chainL2} for every $c\in(0,1)$.
The bound \eqref{eq:chainIteration} follows from
$\|v\|_{L^2(B_0)}\le\|v\|_{H^1(B_0)}$.
\end{proof}

\subsection{Propagation to the outer face}

\begin{proposition}[Quantitative control of $\eta(h)$]
\label{prop:eta}
Let $w=u_1-u_2$ on $D_{12}$ for the scalar problem and set $p=n/2+1$.
There are a priori constants $C\ge1$, $\kappa,K_0>0$, and $c\in(0,1)$
such that the following estimates hold for $0<h<h_1$.
\begin{enumerate}[label=(\roman*)]
\item for every pair $O_1,O_2\in\cA$,
\begin{equation}
\label{eq:etaVq}
 \eta(h)
 \le Ch^{-p}M_1
 \left(\frac{\eps_{\rm sc}}{CM_1}\right)^{c\exp(-K_0h^{-n})};
\end{equation}
\item if, in addition, $d_H(\partial O_1,\partial O_2)\le d_*$, then
\begin{equation}
\label{eq:etaV}
 \eta(h)
 \le Ch^{-p}M_1
 \left(\frac{\eps_{\rm sc}}{CM_1}\right)^{c h^\kappa}.
\end{equation}
\end{enumerate}
In particular, $\eta(h)=0$ for every $0<h<h_1$ if $\eps_{\rm sc}=0$.
\end{proposition}

\begin{proof}
The function $w$ is harmonic in $D_{12}$ and vanishes on $\partial\Om$, and
Lemma~\ref{lem:energy}, applied to $u_1$ and $u_2$, gives, with an a priori
constant $C_{\rm e}\ge1$,
\[
 \norm{w}_{H^1(D_{12})}\le M:=C_{\rm e}M_1 .
\]
Suppose first that $0<\eps_{\rm sc}<M$.  Since $\mathcal C_0\subset D_{12}$,
Lemma~\ref{lem:boundaryCauchy} gives
\begin{equation}
\label{eq:seed}
 \norm{w}_{H^1(B_*)}
 \le CM\left(\frac{\eps_{\rm sc}}{M}\right)^{\vartheta_0}.
\end{equation}
Fix $x\in F^1_h$.  By Lemma~\ref{lem:slice}(iv), $x\in\partial G^h$, so there
is a point $x'\in G^h$ with $|x-x'|<h/32$.  Let
$B_0=B_*,\ldots,B_N=B(x',h/16)$ be the chain in $D_{12}$ provided by
Lemma~\ref{lem:coreChainsRough} in case (i), and by
Lemma~\ref{lem:coreChainsClose} in case (ii).
Lemma~\ref{lem:chainIteration}, in the form \eqref{eq:chainIteration},
together with \eqref{eq:seed}, yields
\[
 \norm{w}_{L^2(B(x',h/16))}
 \le CM\left(\frac{\eps_{\rm sc}}{M}\right)^{c\vartheta_0\theta^N}.
\]
The ball $B(x,h/32)$ is contained in $B(x',h/16)$, where $w$ is harmonic;
the mean value property and the interior gradient estimate, together with
$h\le1$, give
\[
 |w(x)|+|\nabla w(x)|
 \le Ch^{-n/2-1}\norm{w}_{L^2(B(x',h/16))}.
\]
Finally,
\[
 \theta^N\ge\exp\big(-C_N\log(1/\theta)\,h^{-n}\big)
 \quad\text{in case (i)},
 \qquad
 \theta^N\ge\theta^{N_1}h^{S_1\log(1/\theta)}
 \quad\text{in case (ii)}.
\]
Taking the supremum over $x\in F^1_h$ proves \eqref{eq:etaVq} and
\eqref{eq:etaV} with $p=n/2+1$, $K_0=C_N\log(1/\theta)$, and
$\kappa=S_1\log(1/\theta)$, after renaming constants.

If $\eps_{\rm sc}\ge M=C_{\rm e}M_1$, then
$|w|+|\nabla w|\le C_I' M_1$ on $F^1_h$ by Corollary~\ref{cor:innerC1}.
For either exponent $\tau$ in (i)--(ii) we have $0<\tau\le c<1$ and
$h^{-p}\ge1$. Thus for $C\ge C_{\rm e}\ge1$ the right-hand side is at
least $C^{1-c}M_1$, which dominates $C_I' M_1$ for sufficiently large $C$.
If $\eps_{\rm sc}=0$, Lemma~\ref{lem:boundaryCauchy} applies with every
$\eps\in(0,M)$, so $w=0$ on $B_*$; the chain argument above then gives $w=0$
on $B(x',h/16)$ for every $x'\in G^h$, hence $\eta(h)=0$.
\end{proof}

\section{Quantitative lower bounds for the solution energy}
\label{sec:lower}

\subsection{Lower energy bounds in the exterior collar}

\begin{lemma}[Scalar energy anchor]
\label{lem:anchorScalar}
Let $A(t)=\{x\in\Om:\dist(x,\partial\Om)<t\}$ with
$0<t<\min\{d_0,r_{\partial\Om}\}$ fixed. Every scalar solution satisfies
\begin{equation}
\label{eq:anchorScalar}
 \int_{D_O}|\nabla u|^2\,dx\ge\int_{A(t)}|\nabla u|^2\,dx\ge c(t)m_0^2 .
\end{equation}
\end{lemma}

\begin{proof}
The collar $A(t)$ is connected because $\partial\Om$ is connected. Let
$c_A$ be the mean of $u$ there. Poincar\'e--Wirtinger and the trace theorem
on this fixed collar give
\[
 \norm{f-c_A}_{H^{1/2}(\partial\Om)}
 \le C\norm{u-c_A}_{H^1(A(t))}
 \le C\norm{\nabla u}_{L^2(A(t))}.
\]
By \eqref{eq:m0scalar}, the left side is at least $m_0$.
\end{proof}

\begin{lemma}[Elastic energy anchor]
\label{lem:anchorElastic}
For the same fixed collar $A(t)$, every elastic solution satisfies
\begin{equation}
\label{eq:anchorElastic}
 \int_{D_O}|\varepsilon(u)|^2\,dx
 \ge\int_{A(t)}|\varepsilon(u)|^2\,dx\ge c(t)m_0^2 .
\end{equation}
\end{lemma}

\begin{proof}
Let $r_A$ be the $L^2(A(t))$-projection of $u$ onto the rigid motions.
The projection removes the kernel of the symmetric gradient on the
connected collar. Korn's inequality modulo rigid motions and the trace theorem give
\[
 \norm{f-r_A}_{H^{1/2}(\partial\Om;\R^n)}
 \le C\norm{u-r_A}_{H^1(A(t);\R^n)}
 \le C\norm{\varepsilon(u)}_{L^2(A(t))}.
\]
The left-hand side is at least $m_0$ by \eqref{eq:m0elastic}.
\end{proof}

\subsection{Interior propagation of smallness}

\begin{proposition}[Scalar propagation of gradient energy]
\label{prop:LPSscalar}
There exist $A,B>0$ and $0<r_{\rm prop}\le\min\{1,\rho_*\}$ such that, for
every $O\in\cA$, every scalar Signorini solution, and every ball satisfying
$B(y,2\rho)\subset D_O$, $0<\rho<r_{\rm prop}$, one has
\[
 \int_{B(y,\rho)}|\nabla u|^2\,dx
 \ge
 \exp(-A\rho^{-B})
 \int_{D_O}|\nabla u|^2\,dx.
\]
The constant $A$ may depend on $F_0$. The exponent $B$ and the upper
radius $r_{\rm prop}$ depend only on the geometric data and dimension.
\end{proposition}

\begin{proof}
Set $t_{\rm col}=\tfrac14\min\{d_0,r_{\partial\Om}\}$. Lemma~\ref{lem:anchorScalar}
gives $\int_{A(t_{\rm col})}|\nabla u|^2\ge c_E m_0^2$. Boundary Schauder
estimates on the larger obstacle-free collar $A(2t_{\rm col})$, the prescribed
Dirichlet norm, and Lemma~\ref{lem:sup} give
$\|\nabla u\|_{L^\infty(A(t_{\rm col}))}\le CM_1$. Since $|A(t)|\le C_{\Om}t$
for $t\le t_{\rm col}$, there is $C'>0$ such that
$\int_{A(t)}|\nabla u|^2\le C'M_1^2t$. Choose
\[
 t_{\rm cut}=\min\Big\{\rho_*,\frac{t_{\rm col}}{4},
              \frac{c_E m_0^2}{2C'M_1^2}\Big\}.
\]
The band $A_*=A(t_{\rm col})\setminus\overline{A(t_{\rm cut})}$ contains at least
$c_E m_0^2/2$ of gradient energy. Each $x\in A_*$ has
$\delta_D(x)>t_{\rm cut}$ in $D=D_O$, since $\dist(x,O)\ge d_0-t_{\rm col}$.
A maximal $c_*t_{\rm cut}$-separated set in $A_*$ gives a cover by at
most $Ct_{\rm cut}^{-n}$ balls of radius $c_*t_{\rm cut}$ with centers
in $A_*$. Here $c_*=1/8$ is the endpoint radius factor in
Lemma~\ref{lem:chains}. At least one of these balls $B_a$ satisfies
\begin{equation}
\label{eq:anchorBall}
 \int_{B_a}|\nabla u|^2\,dx\ge c(F_0)\, m_0^2.
\end{equation}

At the center of $B_a$ the clearance exceeds $t_{\rm cut}$, and
$B(y,2\rho)\subset D_O$ gives clearance at least $2\rho$ at $y$.
Lemma~\ref{lem:chains} with $s_x=t_{\rm cut}$ and $s_y=\rho$ joins
$B_a=B_0$ to $B_N=B(y,c_*\rho)$ by a chain in $D_O$ of length
\[
 N\le C(F_0)+C(1+|\log\rho|).
\]
Let $E_j=\int_{B_j}|\nabla u|^2$ and
$E=\int_{D_O}|\nabla u|^2$.  Each component $\partial_i u$ of the gradient is
harmonic in $D_O$.  For one chain link write $B_j=B(x,r)$ and
$B_{j+1}=B(y,R)$, so that $|x-y|\le r/2$ and $R\in[r/2,2r]$ by
Definition~\ref{def:chain}, and use the concentric balls about $y$ of
radii $r/4$, $3r/2$, and $2r$:
\[
 B(y,r/4)\subset B_{j+1},\qquad
 B_j\subset B(y,3r/2),\qquad
 B(y,2r)\subset B(x,5r/2)\subset4B_j .
\]
The standard three-ball inequality for harmonic functions on these
concentric balls, whose radius ratios are fixed, gives
\[
 \int_{B_j}|\partial_i u|^2
 \le C\Big(\int_{B_{j+1}}|\partial_i u|^2\Big)^{\!\theta}
 \Big(\int_{4B_j}|\partial_i u|^2\Big)^{\!1-\theta},
 \qquad 0<\theta<1,
\]
with uniform constants.  Summing over $i$ with the elementary inequality
\[
 \sum_ia_i^\theta b_i^{1-\theta}
 \le\Big(\sum_ia_i\Big)^{\!\theta}\Big(\sum_ib_i\Big)^{\!1-\theta},
\]
bounding the last factor by
$E$, and normalizing by $E$ yields
\[
 \frac{E_j}{E}\le C
 \left(\frac{E_{j+1}}{E}\right)^\theta .
\]
Since $E_0>0$ by \eqref{eq:anchorBall}, the last inequality gives
$E_j>0$ by induction.
With $e_j:=E_j/E$ and $\ell_j:=-\log e_j$ this reads
$\ell_{j+1}\le\theta^{-1}(\ell_j+\log C)$, whence
\[
 \ell_N\le\theta^{-N}\Big(-\log e_0+\frac{\log C}{1-\theta}\Big);
\]
the anchor \eqref{eq:anchorBall} together with $E\le CM_1^2$ bounds
$-\log e_0$ by $C(F_0)$, so
\[
 \frac{E_N}{E}
 \ge \exp(-C(F_0)\,\theta^{-N})
 \ge \exp(-A\rho^{-B}),
\]
because $\theta^{-N}\le C(F_0)\rho^{-B}$. The exponent $B$ depends
only on $\theta$ and the logarithmic coefficient in \eqref{eq:chainCount}.
The terminal ball $B_N=B(y,c_*\rho)$ lies in $B(y,\rho)$.
\end{proof}

\begin{remark}[Interior propagation versus boundary doubling]
\label{rem:interiorVsBoundary}
The interior estimate above gives an exponentially small lower bound for
gradient energy. Under fixed homogeneous boundary conditions, boundary
doubling gives polynomial propagation \cite[Propositions~3.5 and~4.5]{ABRV}.
A polynomial lower bound for gradient energy in the protrusion ball,
uniform over the data and obstacle class, would give a single-logarithmic
modulus by the argument of Section~\ref{sec:scalar}. Results on thin obstacle frequency and doubling
involve additional control, for example a frequency bound and coefficient
hypotheses \cite{GarofaloPetrosyan,FocardiSpadaro,KochRulandShi,AndreucciFocardiSpadaro}.
Obtaining the required bound when the contact regime varies along the wall
remains open. For one-sign data, see Remark~\ref{rem:signDefinite}.
\end{remark}

The elastic analogue rests on the three-sphere inequality for the strain
proved by Di Fazio--Francini--Raciti--Vessella
\cite[Theorem~5.1]{DiFazioFranciniRacitiVessella}.  Writing $\mu_{\rm D}$
for the shear coefficient in the cited paper, its hypotheses are
\[
 \lambda,\mu_{\rm D}\in C^{0,1},\qquad
 \norm{\lambda}_{C^{0,1}}+\norm{\mu_{\rm D}}_{C^{0,1}}\le M_{\rm D},
 \qquad
 \mu_{\rm D}\ge\alpha_{\rm D}>0,\qquad
 2\mu_{\rm D}+n\lambda\ge\beta_{\rm D}>0.
\]
The theorem gives
$\vartheta_L=\vartheta_L(\alpha_{\rm D},\beta_{\rm D},M_{\rm D})
\in(0,1]$ such that every Lam\'e solution
$u\in H^1(B_R)$ satisfies, for all $0<r_1<r_2<r_3<\vartheta_LR$,
\begin{equation}
\label{eq:strainThreeSphere}
 \int_{B_{r_2}}|\varepsilon(u)|^2\,dx
 \le C\Big(\int_{B_{r_1}}|\varepsilon(u)|^2\,dx\Big)^{\delta_{\rm s}}
 \Big(\int_{B_{r_3}}|\varepsilon(u)|^2\,dx\Big)^{1-\delta_{\rm s}},
\end{equation}
with $C$ and $\delta_{\rm s}\in(0,1)$ depending additionally only on the
two radius ratios. The bounds \eqref{eq:elasticCoercivity} ensure these
hypotheses.\footnote{In \cite{DiFazioFranciniRacitiVessella}, the stress
following (3) has shear term $\mu_{\rm D}\varepsilon(u)$, whereas (7)
uses $2\mu_{\rm D}\varepsilon(u)$. Under the first convention
$\mu_{\rm D}=2\mu$ and $2\mu_{\rm D}+n\lambda\ge\kappa_0+2\mu_0$.
Under the second $\mu_{\rm D}=\mu$ and $2\mu_{\rm D}+n\lambda\ge\kappa_0$.
Both coefficient norms are bounded by $2\Lambda_0$.}
For the constant tensor dilation preserves the estimate at every scale. Fix
$a_{\rm s}:=\vartheta_L/8$, so that the radius triple
$(a_{\rm s}s,\,2a_{\rm s}s,\,\vartheta_Ls/2)$ with $R=s$ is admissible at
every scale $s$.

\begin{lemma}[Reverse strain transport]
\label{lem:strainLink}
Let $B_j,B_{j+1}$ be consecutive balls of a chain as in
Definition~\ref{def:chain}, fourfold contained in $D_O$, let $u$ be an
elastic solution, put $s_j=\min\{r_j,r_{j+1}\}$ and
$Q_j=B(x_j,a_{\rm s}r_j)$, and let $E=\int_{D_O}|\varepsilon(u)|^2\,dx>0$.
Then, with fixed $C\ge1$ and $\alpha\in(0,1)$,
\[
 \frac{\int_{Q_j}|\varepsilon(u)|^2\,dx}{E}
 \le C\left(\frac{\int_{Q_{j+1}}|\varepsilon(u)|^2\,dx}{E}\right)^{\alpha}.
\]
\end{lemma}

\begin{proof}
Cover $Q_j$ by $J_0$ balls $B(p_\nu,a_{\rm s}s_j)$ with $p_\nu\in Q_j$;
the number $J_0$ is uniform since $r_j\le2s_j$.  For each $p_\nu$ choose
$z_0=x_{j+1},\dots,z_L=p_\nu$ along the straight segment from $x_{j+1}$
to $p_\nu$ with $|z_{\ell+1}-z_\ell|\le a_{\rm s}s_j$;
since $|p_\nu-x_{j+1}|\le a_{\rm s}r_j+r_j/2\le(2a_{\rm s}+1)s_j$, the
number of steps obeys $L\le N_{\rm micro}$ uniformly, and every ball
$B(z_\ell,s_j)$ lies in $B(x_j,2r_j)\subset4B_j\subset D_O$, because each
$z_\ell$ is within $a_{\rm s}r_j+r_j/2<r_j$ of $x_j$ and $s_j\le r_j$.
With $g_\ell:=E^{-1}\int_{B(z_\ell,a_{\rm s}s_j)}|\varepsilon(u)|^2$, the
inclusion $B(z_{\ell+1},a_{\rm s}s_j)\subset B(z_\ell,2a_{\rm s}s_j)$ and
\eqref{eq:strainThreeSphere}, centered at $z_\ell$ with radii
$(a_{\rm s}s_j,2a_{\rm s}s_j,\vartheta_Ls_j/2)$ and $R=s_j$, give
$g_{\ell+1}\le Cg_\ell^{\delta_{\rm s}}$, the outer factor being bounded
by $E$.  Iterating with $g_0\le1$, using
$B(z_0,a_{\rm s}s_j)\subset Q_{j+1}$, and summing over the fixed cover of
$Q_j$ proves the claim with $\alpha=\delta_{\rm s}^{N_{\rm micro}}$.
\end{proof}

\begin{proposition}[Elastic propagation of strain energy]
\label{prop:LPSelastic}
With the same $r_{\rm prop}$, there are a priori constants $A,B>0$ such
that every elastic Signorini solution with admissible datum satisfies
\[
 \int_{B(y,\rho)}|\varepsilon(u)|^2\,dx
 \ge
 \exp(-A\rho^{-B})
 \int_{D_O}|\varepsilon(u)|^2\,dx
\]
whenever $B(y,2\rho)\subset D_O$ and $0<\rho<r_{\rm prop}$; here $A$ may depend
on $F_0$, while $B$ does not.
\end{proposition}

\begin{proof}
For $t_{\rm col}=\tfrac14\min\{d_0,r_{\partial\Om}\}$,
Lemma~\ref{lem:anchorElastic} gives
$\int_{A(t_{\rm col})}|\varepsilon(u)|^2\ge c_E m_0^2$, now with the elastic
collar constant. Boundary estimates for the Lam\'e Dirichlet problem on
the larger obstacle-free collar $A(2t_{\rm col})$, using Lemma~\ref{lem:energy}
and the prescribed boundary norm, give
$\|\varepsilon(u)\|_{L^\infty(A(t_{\rm col}))}\le CM_1$ \cite{ADN}.
Consequently $\int_{A(t)}|\varepsilon(u)|^2\le C'M_1^2t$ for $t\le t_{\rm col}$.
With the elastic values of $c_E,C'$ in the definition of $t_{\rm cut}$,
the band $A_*$ contains at least $c_E m_0^2/2$ of strain energy.
A separated net in $A_*$ covers it by at most $Ct_{\rm cut}^{-n}$ balls of
radius $a_{\rm s}c_*t_{\rm cut}$. Each is the core of an initial chain
ball of radius $c_*t_{\rm cut}$ and entry scale $t_{\rm cut}$.
At least one such core $Q_0=B(x_0,a_{\rm s}c_*t_{\rm cut})$ satisfies
$\int_{Q_0}|\varepsilon(u)|^2\,dx\ge c(F_0)m_0^2$.  Since
$E\le CM_1^2$ by Lemma~\ref{lem:energy} and $E>0$ by
Lemma~\ref{lem:anchorElastic} together with $m_0>0$, the normalized anchor
value obeys $e_0:=E^{-1}\int_{Q_0}|\varepsilon(u)|^2\ge c(F_0)>0$.

Lemma~\ref{lem:chains}, applied with entry scale $s_x=t_{\rm cut}$ and exit
scale $s_y=\rho$, joins $B(x_0,c_*t_{\rm cut})$ to $B(y,c_*\rho)$ by an
admissible chain $B_0,\dots,B_N$ with
$N\le C(F_0)+C(1+|\log\rho|)$ by \eqref{eq:chainCount}.  Writing
$e_j:=E^{-1}\int_{Q_j}|\varepsilon(u)|^2$ for the cores
$Q_j=B(x_j,a_{\rm s}r_j)$, Lemma~\ref{lem:strainLink} gives
$e_j\le Ce_{j+1}^{\alpha}$; since $e_0>0$, this forces every $e_j>0$, so
$\ell_j:=-\log e_j$ is defined and satisfies
$\ell_{j+1}\le\alpha^{-1}(\ell_j+\log C)$, whence
\[
 \ell_N\le\alpha^{-N}\Big(-\log e_0+\frac{\log C}{1-\alpha}\Big)
 \le C(F_0)\,\alpha^{-N}
 \le C(F_0)\,\rho^{-B},
 \qquad B:=N_*\log(1/\alpha),
\]
so that $e_N\ge\exp(-A\rho^{-B})$ with $A=A(F_0)$, while $B$ depends only
on $\alpha$ and the chain-count constant $N_*$.  The terminal core
$Q_N=B(y,a_{\rm s}c_*\rho)$ is contained in $B(y,\rho)$. This proves
the estimate on the target ball.
\end{proof}

\subsection{The lower bound in the retracted region}

\begin{corollary}[Energy forced by Hausdorff separation]
\label{cor:lowerV}
Let $d=d_H(\partial O_1,\partial O_2)>0$, let the indices be ordered as in
Lemma~\ref{lem:protrusion}, and let $z_d$ and $r_d$ be given by that lemma.
There are a priori constants $c,A,B>0$ such that, for every $0<\rho\le r_d$
and every $0<h<\min\{h_1,8r_d\}$,
\begin{equation}
\label{eq:lowerVscalar}
 \int_{U_h}|\nabla u_2|^2\,dx
 \ge c\,m_0^2\exp(-A\rho^{-B})
\end{equation}
in the scalar case.  In elasticity,
\begin{equation}
\label{eq:lowerVelastic}
 \int_{U_h}|\varepsilon(u_2)|^2\,dx
 \ge c\,m_0^2\exp(-A\rho^{-B}).
\end{equation}
The exponent $B$ is that of Proposition~\ref{prop:LPSscalar}, respectively
of Proposition~\ref{prop:LPSelastic}; it does not depend on $F_0$.
\end{corollary}

\begin{proof}
By Lemma~\ref{lem:protrusion},
\[
 B(z_d,\rho)\subset B(z_d,r_d)\subset U_h,
 \qquad
 B(z_d,2\rho)\subset B(z_d,2r_d)\subset D_{O_2}.
\]
Put $\rho':=\min\{\rho,r_{\rm prop}/2\}$, where $r_{\rm prop}$ is the small-radius
threshold of Propositions~\ref{prop:LPSscalar} and~\ref{prop:LPSelastic}.
Apply the relevant proposition to the ball $B(z_d,\rho')$, and then the
corresponding anchor lemma:
\[
 \int_{U_h}|\nabla u_2|^2\,dx
 \ge\int_{B(z_d,\rho')}|\nabla u_2|^2\,dx
 \ge c\,m_0^2\exp(-A\rho'^{-B}),
\]
and similarly for the strain.  Since $\rho\le r_d\le h_0/128$, we have
$\rho'^{-B}\le C\rho^{-B}$ with an a priori constant $C$, so the change from
$\rho'$ to $\rho$ is absorbed into $A$.
\end{proof}

\section{Scalar stability estimates}
\label{sec:scalar}

\subsection{Upper and lower bounds on the retracted energy}
Let $d:=d_H(\partial O_1,\partial O_2)>0$ and order the obstacles as in
Lemma~\ref{lem:protrusion}. Put
\[
 \err:=\frac{\eps_{\rm sc}}{M_1},\qquad
 0<\varrho\le\min\{d,h_0\},\qquad r:=c_d\varrho .
\]
For $0<h<\min\{h_2,r\}$, Corollary~\ref{cor:lowerV},
Proposition~\ref{prop:upperEnergy} and Proposition~\ref{prop:eta} give
\begin{equation}
\label{eq:masterScalar}
 c F_0^{-2} e^{-A r^{-B}}
 \le M_1^{-2}\int_{U_h}|\nabla u_2|^2\,dx
 \le C_1 h+C_1 h^{-p}(\err/C_0)^{\tau(h)},
 \qquad p=n/2+1 .
\end{equation}
Here $C_0\ge1$, the data term vanishes at $\err=0$, and the two admissible
choices of exponent are
\begin{equation}
\label{eq:tauDef}
 \tau(h)=c_0\exp(-K_0h^{-n})\quad\text{for every pair},\qquad
 \tau(h)=c_0 h^\kappa\quad\text{when }d\le d_* .
\end{equation}
Choose
\begin{equation}
\label{eq:hRho}
 h=h(\varrho):=c_h F_0^{-2}e^{-2Ar^{-B}} .
\end{equation}
Since $0<r<1$ and $r^{-1}e^{-2Ar^{-B}}$ is bounded on $(0,1)$,
a sufficiently small a priori $c_h>0$ ensures
\begin{equation}
\label{eq:hRange}
 h(\varrho)<\min\{h_2,r,1\},\qquad
 C_1 h(\varrho)\le \tfrac c2 F_0^{-2}e^{-Ar^{-B}} .
\end{equation}
Absorbing this term in \eqref{eq:masterScalar} yields
\begin{equation}
\label{eq:farNecessary}
 \tfrac c2 F_0^{-2}e^{-Ar^{-B}}
 \le C_1 h(\varrho)^{-p}(\err/C_0)^{\tau(h(\varrho))}.
\end{equation}
In particular, $d>0$ implies $\err>0$. For $0<\err<1$ write $L:=\log(C_0/\err)$.
Taking logarithms in \eqref{eq:farNecessary} gives
\begin{equation}
\label{eq:logMaster}
 \tau(h(\varrho))L
 \le \log(2C_1 F_0^2/c)+Ar^{-B}+p|\log h(\varrho)|
 \le C_2r^{-B}.
\end{equation}

\begin{lemma}[Logarithmic inversion]
\label{lem:inversion}
Let $B>0$, $C_*\ge1$, $0<r\le1$, and $\Lambda\ge e^e$.
There is $C_\dagger=C_\dagger(B,C_*)$ such that
\begin{enumerate}[label=(\roman*)]
\item if $\Lambda\le C_*r^{-B}\exp(C_*r^{-B})$, then
$r\le C_\dagger(\log\Lambda)^{-1/B}$;
\item if $\Lambda\le C_*r^{-B}\exp(C_*\exp(C_*r^{-B}))$, then
$r\le C_\dagger(\log\log\Lambda)^{-1/B}$.
\end{enumerate}
\end{lemma}

\begin{proof}
Put $\xi=r^{-B}\ge1$. Since $C_*\xi\le e^{C_*\xi}$, (i) gives
$\log\Lambda\le2C_*\xi$. In (ii),
$\log\Lambda\le C_*\xi+C_*e^{C_*\xi}\le2C_*e^{C_*\xi}$,
so $\log\log\Lambda\le(\log(2C_*)+C_*)\xi$.
\end{proof}

\subsection{Proof of the coarse estimate}

\begin{proof}[Proof of Proposition~\ref{prop:coarse}]
The assertion is immediate for $d=0$. For $d>0$ take
$\varrho=\min\{d,h_0\}$. Equation~\eqref{eq:hRho} gives
$h(\varrho)^{-n}=c_h^{-n}F_0^{2n}e^{2Anr^{-B}}$. Inserting the
arbitrary-pair exponent from \eqref{eq:tauDef} into \eqref{eq:logMaster}
yields
\begin{equation}
\label{eq:LnecessaryVq}
 L\le C_*r^{-B}\exp\!\big(C_*\exp(C_*r^{-B})\big).
\end{equation}
For $L\ge e^e$, Lemma~\ref{lem:inversion}(ii) now gives
\begin{equation}
\label{eq:coarseMin}
 \min\{d,h_0\}\le C(\log\log L)^{-1/B}.
\end{equation}
Since $L=\log(C_0/\err)$, an a priori $\err_*\in(0,1)$ can be chosen so that
$0<\err<\err_*$ implies $L\ge e^e$ and the right-hand side is less than
$d_*<h_0$. Then the minimum in \eqref{eq:coarseMin} equals $d$, proving
\eqref{eq:coarseResult}.
\end{proof}

\subsection{Proof of the log--log theorem}

\begin{proof}[Proof of Theorem~\ref{thm:scalarV}]
For $0<\err<\err_*$, Proposition~\ref{prop:coarse} gives $d\le d_*$. If
$d>0$, take $\varrho=d$ in \eqref{eq:hRho} and use the second exponent
in \eqref{eq:tauDef}. Equation~\eqref{eq:logMaster} becomes
\begin{equation}
\label{eq:LnecessaryV}
 L\le C_*r^{-B}\exp(C_*r^{-B}),\qquad r=c_dd .
\end{equation}
Lemma~\ref{lem:inversion}(i) gives $d\le C(\log L)^{-1/B}$.
As $\err\downarrow0$, the ratio of $\log\log(e^e+\err^{-1})$ to
$\log L$ tends to one. Decreasing $\err_*$ if necessary gives
$d\le C\omega_B(\err)$ on this interval. For $\err\ge \err_*$,
$\omega_B(\err)\ge\omega_B(\err_*)>0$ and $d\le\diam\Om$, so the same
inequality follows after increasing $C$.

For $\err=0$, \eqref{eq:farNecessary} rules out $d>0$. If
$\partial O_1=\partial O_2=:S$, the material domain $D_{O_i}$ is the
component of $\Om\setminus S$ containing the exterior collar. Indeed,
$D_{O_i}$ is connected, and $D_{O_i}$ and $O_i$ partition $\Om\setminus S$
into relatively open sets. Thus the two material domains coincide, and
each $O_i$ is the union of the remaining components. This proves $O_1=O_2$.
\end{proof}

\begin{remark}[Uniqueness]
\label{rem:zeroError}
The uniqueness theorem of \cite{DLLOZ} also covers the empty obstacle
and negative constant scalar data for smooth boundaries and data.
\end{remark}

\subsection{Single-logarithmic stability for data of one sign}
\label{subsec:onesign}

We use the following interior gradient doubling estimate at the center
of the protrusion ball. All balls in the lemma are centered at the origin.

\begin{lemma}[Gradient doubling at a fixed reference scale]
\label{lem:pureDoubling}
Let $v\in H^1(B_R)$ be a nonconstant weak solution of
$\operatorname{div}(A\nabla v)=0$. Suppose $A$ is symmetric, $A(0)=I$,
$\lambda_* I\le A\le\lambda_*^{-1}I$, and
$R[A]_{C^{0,1}(B_R)}\le L_*$. Write $E(s)=\int_{B_s}|\nabla v|^2$.
There are $\tau\in(0,1]$ and $C\ge1$, depending only on
$n,\lambda_*,L_*$, with the following property. Set $S=\tau R$ and
\[
 Q_S=\frac{S^2 E(S)}{\displaystyle\inf_{a\in\R}\int_{B_S}|v-a|^2}.
\]
For $0<s\le b\le S/2$ one has
\[
 E(b)\le C(2b/s)^K E(s),
\]
where $K\ge1$ depends only on $n,\lambda_*,L_*$ and an upper bound for $Q_S$.
\end{lemma}

\begin{proof}
Dilate $B_R$ to the unit ball and apply the gradient doubling inequality
\cite[Section~7, (7.1)--(7.3)]{ABRV} with dilation factor $b/s$.
In (7.3) the denominator of the frequency quotient is
$\int_{B_S}|v-a_s|^2$, where $a_s$ is the mean of $v$ on $B_s$.
The quotient is bounded by $Q_S$, and the exponent in (7.3) increases
with that bound. Both the quotient and the energy ratio are invariant
under dilation. Increasing $K$ to at least one preserves the inequality.
\end{proof}

\begin{proposition}[Stability for prescribed potentials of one sign]
\label{prop:pureStability}
Under the hypotheses of Theorem~\ref{thm:scalarV}, suppose
$f\ge0$ or $f\le0$ on $\partial\Om$. For the relative flux discrepancy
$\err=\eps_{\rm sc}/M_1>0$ measured on $\Gam$, one has
\begin{equation}
\label{eq:pureStability}
 d_H(\partial O_1,\partial O_2)\le C[\log(e+\err^{-1})]^{-\eta}.
\end{equation}
At $\err=0$ the obstacles agree. If $d=d_H(\partial O_1,\partial O_2)>0$,
order the obstacles as in Lemma~\ref{lem:protrusion}. Its ball
$B(z,r)=B(z_d,r_d)$ satisfies
\begin{equation}
\label{eq:purePolynomial}
 \int_{B(z,r)}|\nabla u_2|^2\,dx\ge c m_0^2 r^K .
\end{equation}
Here $c,C>0$ and $K\ge1$ may depend on the geometric data and $F_0$.
One may take $\eta=1/(K\kappa+1)$ with $\kappa$ from \eqref{eq:tauDef}.
\end{proposition}

\begin{proof}
The center $z$ lies in $O_1$ and hence at distance at least $d_0$ from
$\partial\Om$. By Remark~\ref{rem:signDefinite}, the condition on
$\partial O_2$ is homogeneous Neumann for $f\ge0$ and homogeneous Dirichlet
for $f\le0$. For $z$ near $\partial O_2$, use the adapted flattening $\Phi$
at a nearest boundary point from \cite[Section~7, (7.4)--(7.8)]{ABRV}.
It maps the flat upper side to the material and the plane to $\partial O_2$.
The $C^{1,1}$ charts, their bi-Lipschitz bounds and their radii are uniform
by Definition~\ref{def:class}. The matrix $A$ of the transformed equation
is uniformly elliptic and Lipschitz and satisfies $A_{in}=0$ on the plane
for $i<n$. With $J=\operatorname{diag}(1,\ldots,1,-1)$, extend it below
the plane by $A(x)=J A(Jx)J$. The vanishing mixed coefficients make this
extension Lipschitz. Extend $u_2\circ\Phi$ evenly in the Neumann case and
oddly in the Dirichlet case. The resulting function $v$ satisfies the weak
equation across the plane. Indeed, a test function and its reflection
give their sum on the upper side in the Neumann case. In the Dirichlet
case their difference has zero trace on the plane.

If $z$ is a fixed positive distance from the wall, use an interior ball
with $\Phi=\mathrm{id}$, $A=I$ and $v=u_2$. In either case put
$y=\Phi^{-1}(z)$. A sufficiently small fixed cutoff between the two
cases ensures that $v$ solves its equation on a full ball of uniform
radius about $y$. Normalize at this center by $x=y+T\xi$, where
$T=A(y)^{1/2}$. Then $V(\xi)=v(y+T\xi)$ solves the equation with matrix
$T^{-1}A(y+T\xi)T^{-1}$, which equals $I$ at $\xi=0$. Ellipticity
bounds both $\|T\|$ and $\|T^{-1}\|$. Thus Lemma~\ref{lem:pureDoubling}
applies on a ball $B_R$ in the $\xi$ coordinates with $R,\lambda_*,L_*$
fixed by the geometry. On the material side the map
$\Psi(\xi)=\Phi(y+T\xi)$ is bi-Lipschitz with a uniform bound $L\ge1$.

Write $S=\tau R$ and $E(s)=\int_{B_s}|\nabla V|^2$. Change of variables,
reflection and \eqref{eq:energyBoundScalar} give $E(S)\le C M_1^2$.
In the boundary chart the normalized material occupies the part of $B_R$
on the same side of an affine plane as $0$. In the interior case it occupies
all of $B_R$. Thus $B_{S/4}$ contains a ball
of radius $S/32$ whose double is still in $B_{S/4}$ on the material side.
For example, in the half-space translate its center from $0$ by $S/8$
along the inward normal to the plane. Its image under $\Psi$ contains
a Euclidean ball of fixed radius whose double remains in the material
image of $B_{S/4}$, by the inverse Lipschitz bound. On such a ball,
shrunk if needed to apply Proposition~\ref{prop:LPSscalar}, that
proposition and Lemma~\ref{lem:anchorScalar} give
$E(S/4)\ge c_a(F_0)m_0^2$, with $c_a(F_0)>0$ uniform over the class.

Caccioppoli's inequality gives
$\int_{B_S}|V-a|^2\ge c S^2 E(S/2)$ for every $a\in\R$.
Consequently $Q_S\le C E(S)/E(S/2)\le C F_0^2/c_a(F_0)$.
Lemma~\ref{lem:pureDoubling}, with $b=S/4$, gives
$E(s)\ge c m_0^2(s/S)^K$ for $0<s\le S/4$, with the dependence on
$F_0$ asserted above. Take $s=\min\{S/8,r/(2L)\}$. Then $B_s$
lies on the material side. Otherwise it would meet the plane and
$\Phi(y+T\xi)$ at such a point would be within $Ls\le r/2$ of $z$,
contrary to \eqref{eq:protrusion-ball}. Thus $\Psi(B_s)\subset B(z,r)$.
Since $r\le c_d h_0$, the ratio $s/r$ has a fixed positive lower bound.
Another change of variables proves \eqref{eq:purePolynomial}.

For sufficiently small positive $\err$, Proposition~\ref{prop:coarse}
gives $d\le d_*$. If $d>0$, then $r=c_dd$. For $h<\min(h_2,r)$ the
ball $B(z,r)$ lies in $U_h$. Substitute \eqref{eq:purePolynomial}
into the lower side of \eqref{eq:masterScalar} and take $h=Hr^K$.
Since $r<1$ and $K\ge1$, we may fix $H>0$ so that $h<\min(h_2,r)$ and
$C_1h\le(c/2)F_0^{-2}r^K$. Using $\tau(h)=c_0h^\kappa$ on the upper
side and taking logarithms gives
\[
 \log(C_0/\err)\le C r^{-K\kappa}(1+|\log r|)
                  \le C r^{-(K\kappa+1)} .
\]
This proves \eqref{eq:pureStability} for small positive errors.
For larger errors the diameter of $\Om$ bounds $d$, and at zero error
Theorem~\ref{thm:scalarV} gives uniqueness.
\end{proof}

\subsection{Obstacle detection}

Let $u_O$ solve the Signorini problem in $D_O$, let $u_0$ be the
harmonic extension of $f$ to $\Om$, and put $w=u_O-u_0$ in $D_O$. In this
subsection $\err:=\|\partial_{\nu_\Omega}w\|_{L^2(\Gam)}/M_1$. The harmonic
function $u_0$ is defined on both sides of $\partial O$.

\begin{lemma}[Single-obstacle retraction]
\label{lem:detectionFace}
There are a priori constants $C,C_0\ge1$, $\kappa>0$, $c>0$, and
$h_3\in(0,h_0)$ such that, for $0<h<h_3$,
\[
 M_1^{-2}\int_O|\nabla u_0|^2\,dx
 \le Ch+Ch^{-p}(\err/C_0)^{c h^\kappa},
 \qquad p=n/2+1 .
\]
\end{lemma}

\begin{proof}
Choose $h_3\le\min\{r_c,\rho_*,h_0/2\}$. The open offset $\{d_O<h\}$
contains $O$, has boundary $\Sigma_h(O)$ oriented by $m=\nabla d_O$,
and stays at least $d_0/2$ from $\partial\Om$. The divergence theorem
gives
\[
 \int_O|\nabla u_0|^2\,dx
 \le \int_{\{d_O<h\}}|\nabla u_0|^2\,dx
 =\int_{\Sigma_h(O)}u_0\,\partial_m u_0\,d\HH .
\]
On $\Sigma_h(O)$,
$u_0\partial_m u_0=u_O\partial_m u_O-w\partial_m u_0-u_O\partial_m w$.
The two-sided wall bound in Lemma~\ref{lem:wallScalar},
Lemma~\ref{lem:sup}, and the interior gradient estimate for $u_0$ give
\begin{equation}
\label{eq:detFace}
 u_0\partial_m u_0\le CM_1^2h+CM_1(|w|+|\nabla w|)
 \qquad\text{on }\Sigma_h(O).
\end{equation}
The difference $w$ has zero trace on $\partial\Om$ and
$\|w\|_{H^1(D_O)}\le CM_1$. For $x\in\Sigma_h(O)$ its clearance is
$\delta_D(x)=h$. Apply Lemma~\ref{lem:chains} with endpoints $x_*,x$,
entry scale $\min\{\rho_*,r_*\}$ and exit scale $h$. The concentric
connector at $x_*$ gives a chain from $B_*$ to $B(x,c_*h)$ with
$N\le C+N_*\log(\rho_*/h)$ links. Lemma~\ref{lem:boundaryCauchy},
Lemma~\ref{lem:chainIteration} and the interior pointwise bounds give, for $0<\err\le1$,
\[
 |w(x)|+|\nabla w(x)|
 \le Ch^{-p}M_1(\err/C_0)^{c h^\kappa}.
\]
For $\err\ge1$ the interior bound from $\|w\|_{H^1(D_O)}\le CM_1$
gives the same estimate after enlarging its prefactor, since
$(\err/C_0)^{ch^\kappa}$ is bounded below by a fixed positive constant.
At $\err=0$ the difference vanishes in the connected material domain by
unique continuation. Integrating \eqref{eq:detFace} and using the
uniform area bound on $\Sigma_h(O)$ proves the estimate.
\end{proof}

\begin{proof}[Proof of Corollary~\ref{cor:detection}]
Write $E_y(s):=\int_{B(y,s)}|\nabla u_0|^2\,dx$ and
$Y:=\{y\in\overline\Om:\dist(y,\partial\Om)\ge d_0\}$. Fix
$R=\min\{d_0/4,1/4\}$. We first show that for every $y\in Y$,
\begin{equation}
\label{eq:detFixedEnergy}
 aM_1^2\le E_y(R)\le E_y(2R)\le bM_1^2
\end{equation}
with $a>0$ depending only on the fixed data, including $F_0$, and
$b\ge a$. The upper bound follows from the fixed-domain energy estimate.
For the lower bound, suppose normalized data $f_j/M_{1,j}$ with
$M_{1,j}/m_{0,j}\le F_0$ and centers $y_j\in Y$ give normalized energies
$E_{y_j}(R)/M_{1,j}^2$ tending to zero. The normalized data are bounded in $C^{2,\alpha_0}(\partial\Om)$.
A subsequence converges in $C^1$, hence in $H^{1/2}$, and $y_j\to y\in Y$.
Their harmonic extensions converge in $H^1(\Om)$. Since $B(y,R/2)
\subset B(y_j,R)$ for all large $j$, the limiting extension has zero
gradient on $B(y,R/2)$ and is constant on $\Om$ by unique continuation.
The limiting trace has $H^{1/2}$ distance at least $1/F_0$ from the
constants, giving a contradiction.

The harmonic expansion at $y$ of each component of $\nabla u_0$,
together with orthogonality of spherical harmonics of different degrees,
expresses $E_y(s)$ as a sum of nonnegative multiples of $s^{n+2j}$ for
$0<s\le 2R$, $j\ge0$. It follows by H\"older's inequality that
$\log E_y(s)$ is convex in $\log s$. Comparing the slopes on $[s,R]$
and $[R,2R]$ in the logarithmic variable, we obtain
\begin{equation}
\label{eq:detPolynomialEnergy}
 E_y(s)\ge E_y(R)(s/R)^{K},\qquad 0<s\le R,\qquad
 K:=1+\log_2(b/a).
\end{equation}

Take an inball $B(y,\iota)\subset O$ and put
$q:=\min\{\iota/(2R),1\}$. Since $y\in Y$ and $B(y,Rq)\subset O$,
\eqref{eq:detFixedEnergy}--\eqref{eq:detPolynomialEnergy} imply
$M_1^{-2}\int_O|\nabla u_0|^2\,dx\ge a q^K$. For $0\le \err\le1$, choose
$h=Hq^K$ in Lemma~\ref{lem:detectionFace}, where $0<H<h_3$ and
$CH\le a/2$. Then
\[
 \tfrac a2 q^K \le C H^{-p}q^{-Kp}
          (\err/C_0)^{cH^\kappa q^{K\kappa}} .
\]
This excludes $\err=0$. For $0<\err\le1$ we may increase $C_0$ to at least
$2$ by enlarging the prefactor by a fixed constant, since the exponents
are bounded. Taking logarithms yields
\[
 \log(C_0/\err)\le Cq^{-K\kappa}(1+|\log q|)
 \le Cq^{-P},\qquad P:=K\kappa+1 .
\]
For $\err\le1$ the left-hand side controls $\log(e+\err^{-1})$ up to a fixed
factor. For $\err\ge1$, $\log(e+\err^{-1})\le\log(e+1)$ and $q\le1$.
Since $\iota\le\max\{2R,\diam\Om\}\,q$, both ranges give
\[
 \log(e+\err^{-1})\le C\iota^{-P}.
\]
This proves \eqref{eq:detectionResult}. Exponentiation yields
$\err\ge\exp(-C\iota^{-P})$, which implies \eqref{eq:detectionThreshold}.
\end{proof}

\begin{remark}
In \eqref{eq:detPolynomialEnergy} the background field is harmonic on a
fixed ball about the incenter, since the incenter is at least $d_0$ from
$\partial\Om$. For two obstacles the ball in Lemma~\ref{lem:protrusion}
can approach $\partial O_2$ as the Hausdorff distance tends to zero.
\end{remark}

\section{Extension to homogeneous isotropic elasticity}
\label{sec:elastic}

The solutions for the two obstacles share the constant Lam\'e tensor in
\eqref{eq:elasticCoercivity}. Thus their difference solves the homogeneous
Lam\'e system in the common exterior.

\begin{theorem}[Elastic log--log stability]
\label{thm:elasticV}
Assume Hypothesis~\ref{hyp:elasticInputs} for the admissible class.
Let $O_1,O_2\in\cA$ and let $u_i$ be the elastic Signorini solutions for
a common datum satisfying \eqref{eq:m0elastic}. There are a priori
constants $C,B>0$ such that
\begin{equation}
\label{eq:elasticVresult}
 d_H(\partial O_1,\partial O_2)\le C\omega_B(\eps_{\rm el}/M_1).
\end{equation}
The exponent $B$ depends only on the geometric and Lam\'e parameters.
The constant $C$ may additionally depend on $F_0$ and on the constants
in Hypothesis~\ref{hyp:elasticInputs}. If $\eps_{\rm el}=0$, then $O_1=O_2$.
\end{theorem}

\subsection{Elastic continuation to the outer face}

\begin{proposition}[Elastic control of $\eta(h)$]
\label{prop:etaElastic}
Let $w=u_1-u_2$ be the elastic difference on $D_{12}$, and define
$\eta(h)$ by \eqref{eq:etaDef}. There exist a priori constants
$C,C_0\ge1$, $K_0,\kappa>0$ and $c_0\in(0,1)$ such that for
$0<h<h_1$, writing $\err:=\eps_{\rm el}/M_1$,
\[
 \eta(h)\le C h^{-n/2-1} M_1 (\err/C_0)^{\tau(h)} ,
\]
with $\tau(h)=c_0\exp(-K_0h^{-n})$ for all pairs and
$\tau(h)=c_0h^\kappa$ when $d_H(\partial O_1,\partial O_2)\le d_*$.
The constants in this proposition are independent of the contact
regularity assumption.
\end{proposition}

\begin{proof}
The elastic difference has zero exterior displacement trace and
$\|w\|_{H^1(D_{12})}\le CM_1$ by Lemma~\ref{lem:energy}.
Proposition~\ref{prop:lameCauchy} gives
$\|w\|_{H^1(B_*)}\le CM_1(\err/C_0)^{\vartheta_{\rm el}}$.
Fix $x\in F^1_h$ and choose $x'\in G^h$ with $|x-x'|<h/32$.
For $0<\err\le1$, the chains of Lemmas~\ref{lem:coreChainsRough} and \ref{lem:coreChainsClose}
join $B_*$ to $B(x',h/16)$. Proposition~\ref{prop:lameChain} gives
\[
 \|w\|_{L^2(B(x',h/16))}
 \le CM_1(\err/C_0)^{c\vartheta_{\rm el}\theta^N}.
\]
The ball $B(x,h/32)$ lies in the terminal ball. Interior estimates for the
Lam\'e system bound $|w(x)|+|\nabla w(x)|$ by
$Ch^{-n/2-1}\|w\|_{L^2(B(x',h/16))}$. The respective chain counts
$N\le C_Nh^{-n}$ and $N\le N_1+S_1\log(1/h)$ give the asserted
exponents. For $\err\ge1$, use $B(x,h/2)\subset D_{12}$ and the global
energy bound to obtain $|w(x)|+|\nabla w(x)|\le Ch^{-n/2-1}M_1$.
Both possible values of $(\err/C_0)^{\tau(h)}$ are bounded below by a fixed
positive constant in this range. If $\err=0$, the Cauchy estimate gives
$w=0$ in $B_*$, and unique continuation gives $w=0$ on the component
of $D_{12}$ containing $G^h$.
\end{proof}

\subsection{Proof of the elastic theorem}

\begin{proof}[Proof of Theorem~\ref{thm:elasticV}]
Let $d=d_H(\partial O_1,\partial O_2)>0$, order the indices as in
Lemma~\ref{lem:protrusion}, take $0<\varrho\le\min\{d,h_0\}$, and set
$r=c_d\varrho$. Write $\beta=\beta_{\rm el}$ and $\err=\eps_{\rm el}/M_1$.
Under Hypothesis~\ref{hyp:elasticInputs}, Corollary~\ref{cor:lowerV},
Proposition~\ref{prop:upperEnergy}, and Proposition~\ref{prop:etaElastic}
give, for $0<h<\min\{h_2,r\}$ and $0\le \err\le1$,
\begin{equation}
\label{eq:elasticMaster}
 cF_0^{-2}e^{-Ar^{-B}}
 \le M_1^{-2}\int_{U_h}|\varepsilon(u_2)|^2\,dx
 \le C_1 h^\beta+C_1h^{-p}(\err/C_0)^{\tau(h)},\qquad p=n/2+1.
\end{equation}
Take $h=c_hF_0^{-2/\beta}\exp(-2Ar^{-B}/\beta)$, with $c_h$ small
enough that $h<\min\{h_2,r,1\}$ and $C_1c_h^\beta<c/2$.
The term $C_1h^\beta$ is absorbed in the lower bound, so $\err=0$ is
impossible when $d>0$. For $0<\err<1$, taking logarithms gives
$\tau(h)\log(C_0/\err)\le Cr^{-B}$ as in \eqref{eq:logMaster}.
The rough exponent in \eqref{eq:tauDef} and Lemma~\ref{lem:inversion}(ii),
with $\varrho=\min\{d,h_0\}$, give $d\le d_*$ for sufficiently small
relative error. We can then take $\varrho=d$. The close-pair
exponent and Lemma~\ref{lem:inversion}(i) give
$d\le C[\log\log(C_0/\err)]^{-1/B}$. Monotonicity of $\omega_B$ and the
diameter bound extend this to \eqref{eq:elasticVresult} for all $\err$,
as in Theorem~\ref{thm:scalarV}. For $\err=0$, equality of boundaries
implies equality of the obstacles by the exterior-component argument
in that theorem.
\end{proof}

\begin{remark}
\label{rem:zeroErrorElastic}
For smooth boundaries and smooth positive Lam\'e coefficients,
\cite{DLLOZ} proves uniqueness directly from the variational contact
conditions. Hypothesis~\ref{hyp:elasticInputs} enters the stability
estimate through the work on the parallel surfaces in
\eqref{eq:elasticMaster}.
\end{remark}

\section*{Acknowledgments}
The author was partially supported by the Simons Foundation Travel Support for Mathematicians (No.~0007730) and the AI for Science Award from Anthropic. The author acknowledged the use of AI tools in editing and polishing this manuscript.

\end{document}